\documentclass[reqno]{amsart}
\usepackage{amssymb}
\usepackage{graphicx}

\usepackage[usenames, dvipsnames]{color}
\usepackage{verbatim}
\usepackage{mathrsfs}
\usepackage{bm}
\usepackage{cite}
\usepackage{bbm}
\usepackage{mathtools}

\numberwithin{equation}{section}

\newtheorem{theorem}{Theorem}[section]

\newtheorem{lemma}[theorem]{Lemma}

\newtheorem{example}[theorem]{Example}

\theoremstyle{definition}
\newtheorem{remark}[theorem]{Remark}

\theoremstyle{definition}

\theoremstyle{definition}

\makeatletter
\def\dashint{\operatorname%
{\,\,\text{\bf-}\kern-.98em\DOTSI\intop\ilimits@\!\!}}
\makeatother

\def\\det{\text{\det}}

\def\Xint#1{\mathchoice
 {\XXint\displaystyle\textstyle{#1}}%
 {\XXint\textstyle\scriptstyle{#1}}%
 {\XXint\scriptstyle\scriptscriptstyle{#1}}%
 {\XXint\scriptscriptstyle\scriptscriptstyle{#1}}%
 \!\int}
\def\XXint#1#2#3{{\setbox0=\hbox{$#1{#2#3}{\int}$}
  \vcenter{\hbox{$#2#3$}}\kern-.5\wd0}}

\def\dashint{\Xint-}

\def\.5{\frac{1}{2}}

\newcommand{\RN}[1]{%
  \textup{\uppercase\expandafter{\romannumeral#1}}%
}

\newcommand{\Div}{\operatorname{div}}
\newcommand{\esssup}{\operatorname*{ess\,sup}}

\newcounter{marnote}

\begin{document}

\title[H\"older regularity for parabolic $p$-Laplace systems]{H\"older regularity for parabolic $p$-Laplace systems with finitely integrable forcing}

\author[Y. Li]{Yan Li}
\address[Y. Li] {School of Mathematical Sciences, Beijing Normal University, Beijing 100875, China. }
\email{yanli25@mail.bnu.edu.cn}

\author[Z.W. Zhao]{Zhiwen Zhao}

\address[Z.W. Zhao]{School of Mathematics and Physics, University of Science and Technology Beijing, Beijing 100083, China.}
\email{zwzhao365@163.com;\,zwzhao365@gmail.com}


\date{\today} 


\maketitle
\begin{abstract}
This paper is devoted to establishing local H\"older regularity for weak solutions to parabolic $p$-Laplace systems with forcing terms of finite integrability in the full singular and degenerate regimes.\ To this end, we reduce space--time H\"older estimates to $L^2$-valued temporal H\"older estimates and time-uniform spatial Campanato estimates.\ Notably, our idea allows us to capture explicit spatial and temporal H\"older exponents.\ We also provide a counterexample in the scalar case to demonstrate the failure of H\"older continuity at the critical spatial integrability threshold
for the forcing term.

\end{abstract}

\maketitle

%

\section{Introduction}
Let $\Omega$ be a bounded smooth domain in $\mathbb R^n$ with $n\geq2$.\ Given $T>0$, set $\Omega_T=\Omega\times(-T,0]$ and denote its parabolic boundary by $\partial_{pa}\Omega_T$. For $p>1$, $N\geq1$ and $P,Q\in\mathbb R^{N\times n}$, define 
\begin{align*}
	p'=\frac{p}{p-1},
	\quad
	P:Q=\sum_{i=1}^N\sum_{j=1}^n P_{ij}Q_{ij},
	\quad
	A_p(Q)=|Q|^{p-2}Q.
\end{align*}
Let $u:\Omega_T\to\mathbb R^N$ satisfy the following initial-boundary value problem:
\begin{equation}\label{PO001}
	\begin{cases}
		\partial_tu-\Div A_p(\nabla u)=b(x,t,u),
		&\text{in }\Omega_T,\\
		u=g(x)\;\,\text{or}\;\, A_p(\nabla u)\nu=0,
		&\text{on }\partial\Omega\times(-T,0),\\
		u(x,-T)=\phi(x),
		&\text{in }\Omega,
	\end{cases}
\end{equation}
where $	\phi\in L^\infty(\Omega;\mathbb R^N),$ $g\in L^\infty(\partial\Omega;\mathbb R^N)$, and $\nu$ represents the outward unit normal to $\partial\Omega.$ The two boundary conditions are considered separately, and the measurable forcing term $b:\Omega_T\times\mathbb R^N\to\mathbb R^N$ is required to obey the following bound:
\begin{equation}\label{AE00}
		|b(x,t,u)|\leq\psi(x,t),\quad\psi\geq0,\quad\psi\in L^{p'}((-T,0);L^q(\Omega;\mathbb{R}^{N})),
		\quad
		q>n.
\end{equation}
A function $u\in C([-T,0];L^{2}(\Omega;\mathbb{R}^{N})) \cap L^{p}((-T,0);W^{1,p}(\Omega;\mathbb{R}^{N}))$ is said to be a weak solution of \eqref{PO001} if for every $-T\leq t_{1}<t_{2}\leq0$,
\begin{align*}
&\int_\Omega u\cdot\varphi dx\Big|_{t_{1}}^{t_{2}}+\int_{t_{1}}^{t_{2}}\int_\Omega\bigl(-u\cdot\partial_t\varphi+A_p(\nabla u):\nabla\varphi\bigr)dxdt=\int_{t_{1}}^{t_{2}}\int_\Omega b(x,t,u)\cdot\varphi dxdt,
\end{align*}
for all $\varphi\in W^{1,2}((-T,0);L^2(\Omega;\mathbb R^N))\cap L^p((-T,0);\mathcal{V}_{p})$, where
\begin{align}\label{A001}
\mathcal{V}_{p}=
\begin{cases}
	W^{1,p}_0(\Omega;\mathbb R^N),
	&\text{for the Dirichlet case},\\
	W^{1,p}(\Omega;\mathbb R^N),
	&\text{for the homogeneous Neumann case}.
\end{cases}
\end{align}
For problem \eqref{PO001}, the classical trace theorem ensures that the assumed energy regularity of the solution together with the Dirichlet trace condition already implies $g\in W^{1-1/p,p}(\partial\Omega;\mathbb{R}^{N})$, where $W^{1-1/p,p}(\partial\Omega;\mathbb{R}^{N})$ denotes the fractional Sobolev trace space of $W^{1,p}(\Omega;\mathbb{R}^{N})$.

A distinctive feature of the parabolic $p$-Laplace system is its degenerate or singular nature, stemming from the fact that the ellipticity modulus $|\nabla u|^{p-2}$ tends to zero for $p>2$ and to infinity for $1<p<2$ as $|\nabla u|\to0$.\ While solutions to the classical homogeneous heat system are smooth in the interior, degeneracy and singularity make the higher regularity theory of parabolic $p$-Laplace systems considerably more involved. Nevertheless, under suitable assumptions, local $C^{1,\theta}$ regularity for some $\theta\in(0,1)$ is a classical result for such nonlinear systems. The study of degeneracy and singularity has led to extensive developments in the regularity theory of quasilinear elliptic and parabolic equations and systems, see e.g. \cite{BDGLS2026,CM2011,CM2014,L2019,D1986,CD1988,DZ2022,DZ2024,D1983,D1993,DM2010,DM201002,DM2011,U2008,E1982,DK1992,L1994,DGV2012,DGV2008,DGV200802,AL1983,DF198501,DF198502,DF1984,C1991,BSS2022,KL2000,L2006}.\ Related regularity results have also been established in the broader framework of doubly nonlinear parabolic equations, see e.g. \cite{I1989,I199401,I199402,I1995,BDMS2018,BDL2021,BDGLS202301,KSU2012,PV1993,VV2022,BFV2018,V2007,DK2007,DKV1991,JX2019,JRX2023,K1988,BDGLS202302}.

Since the introduction of the De Giorgi truncation method in \cite{D1957}, a central problem in nonlinear parabolic regularity theory has been its extension from elliptic to parabolic equations of $p$-Laplace type for establishing H\"older regularity.\ The essential difficulty is that for $p\neq2$, the temporal energy is quadratic whereas the spatial dissipation is of order $p$, so that the classical scaling fails to preserve the balance between them. A decisive breakthrough was made by DiBenedetto \cite{D1986,D1993} through the introduction of intrinsic scaling, which compensates for this mismatch by coupling the temporal scale with the local oscillation of the solution.\ Subsequent advances by DiBenedetto, Gianazza, and Vespri \cite{DGV2008,DGV2012} further exploited this intrinsic geometry through an exponential change of variables, allowing measure information to be propagated over sufficiently long intrinsic time intervals.\ These developments established H\"older regularity for weak solutions to general degenerate quasilinear parabolic equations with gradient-dependent lower-order terms.

Recent work by Hao, Li and Zhao \cite{HLZ202601,HLZ202602} opened a new route to the regularity theory of weak solutions to the classical parabolic $p$-Laplace equation.\ By developing a time-rescaling argument coupled with $L^\infty$ comparison estimates, they derived $L^\infty$-valued temporal Lipschitz regularity away from the initial time.\ The resulting gain in temporal regularity enables them to overcome the difficulties associated with the forward propagation of spatial level-set information and the decay of space--time level-set measures in the course of implementing the method of intrinsic scaling, thereby establishing H\"older continuity of weak solutions for $1<p<2$ and providing an alternative proof for $p>2$.\ The subsequent work \cite{LZ202601} extended this approach to singular and degenerate quasilinear parabolic equations with finitely integrable forcing terms by combining the time-rescaling technique with De Giorgi iteration.

In the intrinsic scaling proof of H\"older continuity for scalar quasilinear parabolic equations, the decay of essential oscillation on smaller intrinsic cylinders follows from estimates for the measures of the solution's superlevel and sublevel sets. For $p\neq2$, these estimates do not apply directly to the individual components of the $p$-Laplace system, since their common diffusion coefficient $|\nabla u|^{p-2}$ depends on the full gradient.\ To address this obstacle, we reduce the pointwise space--time H\"older estimate after any given positive waiting time to two estimates: a spatial Campanato estimate that is uniform in time and an $L^2$-valued temporal H\"older estimate.\ We obtain the spatial oscillation estimate by comparison with a solution of the homogeneous system.\ It controls the difference between a point value and the average over a ball centered at that point, while the second controls the difference between the averages over the same ball at two different times.

Throughout the paper, unless otherwise stated, $C$ stands for a generic positive constant depending only on the prescribed data, including $n$, $p$, $q$, $T$, $\Omega$, $\|\phi\|_{L^\infty(\Omega)}$, $\|g\|_{L^\infty(\partial\Omega)}$, $\|g\|_{W^{1-1/p,p}(\partial\Omega)}$ and $\|\psi\|_{L^{p'}((-T,0);L^q(\Omega))}$.\ Its value may change from line to line. For simplicity, here and below we omit the target space $\mathbb{R}^{N}$ from the notation for norms of vector-valued functions. For $x_0\in\mathbb{R}^n$ and $\rho>0$, let $B_\rho(x_0)$ be the open ball of radius $\rho$ centered at $x_0$. For brevity, we write $B_\rho=B_\rho(0)$. The symbol $\Subset$ denotes compact inclusion.

For $p\in(1,2)\cup(2,\infty)$ and $q>n$, define
\begin{equation}\label{A96}
	\gamma=\frac{1}{p+1},
	\quad \kappa=1-\frac nq,\quad
	\alpha=\frac{\kappa}{n+1+2\kappa},\quad
	\beta=\frac{2\alpha\gamma}{2\alpha+n}.
\end{equation}
Our main results are stated as follows.
\begin{theorem}\label{thm:main}
Given $p\in(1,2)\cup(2,\infty)$, $n\geq2$ and $N\geq1$, let $u:\Omega_T\to\mathbb R^N$ be a weak solution of \eqref{PO001}.\ For every fixed $0<\delta<\min\{1,T\}$, we obtain that for any $\Omega_{\ast}\Subset\Omega$ and all $x,y\in\Omega_{\ast}$, $t,s\in [-T+\delta,0]$,
	\begin{equation}\label{AE19}
		|u(x,t)-u(y,s)|\leq\! C\big(|x-y|^{\alpha}+|t-s|^{\beta}\big),
	\end{equation}
where $\alpha$ and $\beta$ are given by \eqref{A96}, the constant $C$ depends only on $\delta$, $\operatorname{dist}(\Omega_{\ast},\partial\Omega)$ and the above data.
\end{theorem}	
\begin{remark}
Compared with earlier results obtained via the method of intrinsic scaling (see e.g. \cite{DGV2008,LZ202601}), our approach yields explicit spatial and temporal H\"older exponents $\alpha$ and $\beta$, thereby providing a significant quantitative improvement. In addition, we see from the proof of Theorem \ref{thm:main} that the constant $C$ in \eqref{AE19} tends to infinity as $\delta\rightarrow0$ or $\operatorname{dist}(\Omega_{\ast},\partial\Omega)\rightarrow0$.
\end{remark}	
\begin{remark}
For any $B_{\rho}(x_{0})\subset\Omega_{\ast}\Subset\Omega$, it follows from \eqref{AE19} that for all $t,s\in [-T+\delta,0]$,
\begin{align}\label{A16}
	\|u(\cdot,t)-u(\cdot,s)\|_{L^2(B_{\rho}(x_{0}))}\leq\! C|B_{\rho}(x_{0})|^{1/2}|t-s|^{\beta}.
\end{align}	
By contrast with the $L^2$-valued temporal H\"older estimate in Theorem \ref{thm10} below, the local estimate in \eqref{A16} features the crucial volume factor $|B_{\rho}(x_{0})|^{1/2}$. It is precisely this factor that enables the establishment of space--time H\"older regularity for the corresponding scalar equations in the intrinsic-scaling proof of \cite{LZ202601}.
\end{remark}	

In the scalar case, we next give a counterexample demonstrating the failure of spatial and temporal H\"older estimates at the critical integrability exponent $q=n$ for the forcing term.
\begin{example}\label{E01}
Let $n\geq2$ and $1<p<\infty$.\ On $B_1\times(-1,0]$, there exist a forcing term $f\in L^{p'}((-1,0);L^n(B_{1}))$ and a bounded continuous scalar energy solution $u$ to $\partial_tu-\Div A_p(\nabla u)=f$ with zero initial data, zero lateral trace, and zero normal flux such that the solution $u$ fails to be H\"older continuous in any space--time neighborhood of the interior point $(0,-1/2)$.
\end{example}

\begin{remark}
When $p>2$, the criticality of the spatial integrability exponent $q=n$ for the forcing term was already confirmed in \cite[Proposition~1.4]{LZ202601} through a counterexample showing the failure of $L^\infty$-valued temporal H\"older estimates.
	
\end{remark}	

\begin{proof}[Proof of Example \ref{E01}]
For $-1/2<t\leq0$, let
\begin{align*}
	a(t)=\frac{1}{\log\!\left(e/(t+1/2)\right)},\quad\Phi(y)=(1-|y|^{p'})_+^{p'}=\max\big\{(1-|y|^{p'})^{p'},0\big\},
\end{align*}
where $e$ is the base of the natural logarithm. Define
	\begin{align*}
	u(x,t)=
	\begin{cases}
		0, & -1\leq t\leq-1/2,\\
		\displaystyle
		a(t)\Phi\!\Big(\frac{x}{(t+1/2)^{1/p}}\Big),
		& -1/2<t\le0.
	\end{cases}
	\end{align*}
Since $0\le\Phi\le1$ and $a(t)\to0$ as $t\rightarrow-1/2$, the function $u$ is continuous across $t=-1/2$. Moreover, we have
	\begin{align*}
	\operatorname{supp}u(\cdot,t)
	\subset \overline{B_{2^{-1/p}}(0)}
	\Subset B_{1},
	\quad -1/2<t\le0.
	\end{align*}
Thus \(u\) vanishes near the lateral boundary and satisfies both homogeneous boundary conditions. By spatial rescaling, we have
	\begin{align*}
	\int_{-1}^{0}\int_{B_{1}}|\nabla u|^pdxdt=\!\|\nabla\Phi\|_{L^p(B_{1})}^p\int_{-1/2}^{0}a(t)^p(t+1/2)^{n/p-1}dt<\infty.
	\end{align*}
Hence $u\in C([-1,0];L^2(B_{1}))\cap L^p((-1,0);W^{1,p}_0(B_{1}))$.
	
Define $f=\partial_tu-\Div A_p(\nabla u)$. Since $A_p(\nabla\Phi(y))=-(p')^{2(p-1)}(1-|y|^{p'})_+y$, the flux is Lipschitz and vanishes on $\partial B_{1}$. Its weak divergence is therefore bounded and has no surface measure on \(\partial B_{1}\). For \(-1/2<t\le0\), writing $y=x/(t+1/2)^{1/p}$ and using $(t+1/2)a'(t)=a(t)^2$, we obtain
	\begin{align*}
	f(x,t)=\frac{1}{t+1/2}\Big(a(t)^2\Phi(y)-\frac{a(t)}p\,y\cdot\nabla\Phi(y)-a(t)^{p-1}\Div A_p(\nabla\Phi(y))\Big).
	\end{align*}
For $t<-1/2$, we have $f=0$. Since $u=0$ for $t\le-1/2$ and
\begin{align*}
\|u(\cdot,t)\|_{L^2(B_{1})}=a(t)(t+1/2)^{n/(2p)}\|\Phi\|_{L^2(B_{1})}\longrightarrow0,\quad\text{as }t\downarrow-1/2,
\end{align*}
no jump term arises at $t=-1/2$. Since $a(t)^2\leq a(t)$ and the functions $\Phi$, $y\cdot\nabla\Phi$, and $\operatorname{div} A_p(\nabla\Phi)$ are bounded and supported in $\overline{B_{1}}$, it follows that for $-1/2<t\leq0$,
\begin{align*}
\|f(\cdot,t)\|_{L^n(B_{1})}
\leq\! C(n,p)(t+1/2)^{-1/p'}
\bigl(a(t)+a(t)^{p-1}\bigr),
\end{align*}
which implies that
	\begin{align*}
	&\int_{-1}^{0}\|f(\cdot,t)\|_{L^n(B_{1})}^{p'}dt\notag\\
	&\leq\! C\int_{-1/2}^{0}\bigg(\frac{1}{[\log(e/(t+1/2))]^{p'}}+\frac{1}{[\log(e/(t+1/2))]^p}\bigg)\frac{dt}{t+1/2}<\infty.
	\end{align*}
	
Finally, let $e_1=(1,0,\ldots,0)\in\mathbb R^n$. Since $\Phi(0)=1$ and $\Phi(e_1)=0$, we obtain that for $-1/2<t\leq0$,
	\begin{align*}
	u(0,t)=a(t),\quad
	u\bigl((t+1/2)^{1/p}e_1,t\bigr)=0,\quad u(0,-1/2)=0.
	\end{align*}
It then follows that for any $\beta>0$,
	\begin{align*}
	\frac{|u(0,t)-u(0,-1/2)|}{(t+1/2)^\beta}
	=\frac{1}{(t+1/2)^\beta\log(e/(t+1/2))}
	\longrightarrow\infty,
	\quad\text{as }t\downarrow-1/2,
	\end{align*}
and, for any $\alpha>0$,
	\begin{align*}
	\frac{\bigl|u(0,t)-u\bigl((t+1/2)^{1/p}e_1,t\bigr)\bigr|}
	{(t+1/2)^{\alpha/p}}
	=\frac{1}{(t+1/2)^{\alpha/p}\log(e/(t+1/2))}
	\longrightarrow\infty,
	\end{align*}
as $t\downarrow-1/2$. Then \eqref{AE19} fails in every space--time neighborhood of $(0,-1/2)$.
\end{proof}

The rest of the paper proceeds as follows.\ We first establish the global $L^\infty$ estimate and $L^2$-valued temporal H\"older estimates in
Section \ref{SEC002}.\ We then derive the time-uniform spatial Campanato estimate for the homogeneous comparison system in Section \ref{SEC003}.\ With these estimates at hand, we prove Theorem \ref{thm:main} in Section \ref{SEC005}.

\section{Global boundedness and temporal H\"older estimate}\label{SEC002}
Define
\begin{align}\label{mb:quantities}
		\mathcal{Q}_{0}=
		\begin{cases}
			\max\{
			\|\phi\|_{L^\infty(\Omega)},
			\|g\|_{L^\infty(\partial\Omega)}
			\},
			&\text{for the Dirichlet case},\\
			\|\phi\|_{L^\infty(\Omega)},
			&\text{for the homogeneous Neumann case}.
		\end{cases}
		\end{align}
The desired global $L^\infty$ estimate is now given as follows.
\begin{theorem}\label{thm08}
For $p>1$, $n\geq2$ and $N\geq1$, let $u:\Omega_T\to\mathbb R^N$ be an energy weak solution of \eqref{PO001}.\ Then we have
	\begin{equation}\label{mb:bound}
		\|u\|_{L^\infty(\Omega_T)}
		\leq\! C\Big(1+\mathcal{Q}_{0}+\|\psi\|_{L^{p'}((-T,0);L^q(\Omega))}^{\max\{1,p'/2\}}\Big),
	\end{equation}
where $C=C(n,p,q,\Omega,T)$, $q$ and $\mathcal{Q}_{0}$ are, respectively, defined by \eqref{AE00} and \eqref{mb:quantities}.
\end{theorem}

\begin{remark}
The global bound in \eqref{mb:bound} relies on the boundedness of the initial datum, the prescribed lateral boundary condition, and the assumed integrability of the forcing.\ The subcritical counterexample in \cite[Section~5.2, (5.2)]{BDGLS202302} falls outside the scope of this estimate: the explicit singular solution is already unbounded on every time slice before extinction and hence cannot serve as a solution with bounded initial data.
\end{remark}

In contrast to the De Giorgi iteration employed in the proof of \cite[Theorem~3.2]{HLZ202601}, in the following we establish the $L^\infty$ estimate by using a Moser iteration.
\begin{proof}[Proof of Theorem \ref{thm08}]
\noindent\noindent{\bf Step 1.}\ Denote
\begin{align}\label{AE02}		
	\mathcal K_T
	=\max\{1,T^{1/p}\}\|\psi\|_{L^{p'}((-T,0);L^q(\Omega))},
\end{align}	
and
	\begin{equation}\label{mb:normalization}
		L=2\bigl(1+\mathcal{Q}_{0}+\mathcal K_T^{\max\{1,p'/2\}}\bigr),
		\quad
		U=L^{-1}u,
		\quad
		\Lambda=L^{p-2},
		\quad
		F=L^{-1}b(x,t,u).
	\end{equation}
	Then we have
	\begin{equation}\label{mb:normalized-equation}
		\partial_tU-\Lambda\Div A_p(\nabla U)=F,
		\quad
		\|F\|_{L^{p'}((-T,0);L^q(\Omega))}
		\leq L^{-1}\|\psi\|_{L^{p'}((-T,0);L^q(\Omega))},
	\end{equation}
	and
	\begin{equation}\label{mb:normalized-data}
		|U(\cdot,-T)|\le\tfrac12,
		\quad
		|\operatorname{Tr}U|\le\tfrac12
		\quad\text{in the Dirichlet case},
		\quad
		L^{-1}\mathcal K_T\leq1,
	\end{equation}
where $\mathcal{K}_{T}$ is given by \eqref{AE02} and $\operatorname{Tr}$ represents the trace operator. For brevity, denote
	\begin{equation}\label{AE39}
		\mathfrak{U}=(|U|-\tfrac12)_+=\max\{|U|-\tfrac12,0\}.
	\end{equation}
For $q$ as in \eqref{AE00}, define
\begin{equation*}
	h_R(s)
	=
	\min\big\{(s-\tfrac12)_+,R\big\}^{q-1}
	=
	\begin{cases}
		0,
		&0\le s\le\tfrac12,
		\\[1mm]
		(s-\tfrac12)^{q-1},
		&\tfrac12<s<\tfrac12+R,
		\\[1mm]
		R^{q-1},
		&s\ge\tfrac12+R.
	\end{cases}	
\end{equation*}
Then we derive
\begin{equation*}
	h_R(s)\geq0,
	\quad
	h_R'(s)
	=
	\begin{cases}
		(q-1)(s-\tfrac12)^{q-2},
		&\tfrac12<s<\tfrac12+R,
		\\[1mm]
		0,
		&s<\tfrac12
		\ \text{or}\ s>\tfrac12+R.
	\end{cases}
\end{equation*}
Choose the radial map
\begin{equation*}
	\Theta_{R}(z)
	=
	\begin{cases}
		0,
		&|z|\le\tfrac12,
		\\[1mm]
		\displaystyle
		\frac{z}{|z|}
		\left(|z|-\tfrac12\right)^{q-1},
		&\tfrac12<|z|<\tfrac12+R,
		\\[1.5mm]
		\displaystyle
		R^{q-1}\frac{z}{|z|},
		&|z|\ge\tfrac12+R,
	\end{cases}
	\qquad z\in\mathbb R^N,
\end{equation*}
and define the solution-dependent test
\begin{equation*}
	\varphi_{R}(x,t)
	=
	\Theta_{R}(U(x,t))
	=
	\begin{cases}
		\displaystyle
		\frac{U}{|U|}\min\{\mathfrak{U},R\}^{q-1},
		&|U|>\tfrac12,
		\\[2mm]
		0,
		&|U|\le\tfrac12,
	\end{cases}
\end{equation*}
where $\mathfrak{U}$ is given by \eqref{AE39}. For $|z|>1/2$, let $e_z=z/|z|$. Then we have
\begin{align*}
\nabla \Theta_{R}(z)
=
h_R'(|z|)\,e_z\otimes e_z
+
\frac{h_R(|z|)}{|z|}
\bigl(I-e_z\otimes e_z\bigr),
\end{align*}
where $\otimes$ represents the tensor product and $I$ is the identity matrix.\ On $\{|z|<1/2\}$, we have $\nabla\Theta_{R}(z)=0$. In view of $q>2$, we obtain
\begin{equation*}
	\|\Theta_{R}\|_{L^\infty(\mathbb R^N)}
	\leq R^{q-1}<\infty,
	\quad
	\|\nabla\Theta_{R}\|_{L^\infty(\mathbb R^N)}
	\leq(q-1)R^{q-2}+2R^{q-1}<\infty.
\end{equation*}
Thus $\Theta_{R}$ is globally Lipschitz, and
\begin{align*}
\varphi_{R}
\in
L^\infty((-T,0);L^2(\Omega;\mathbb R^N))
\cap
L^p((-T,0);\mathcal{V}_{p}),
\end{align*}
where $\mathcal{V}_{p}$ is defined by \eqref{A001}. In the Dirichlet case, we have from \eqref{mb:normalized-data} that
\begin{equation*}
	\operatorname{Tr}\varphi_{R}=\Theta_{R}(\operatorname{Tr}U)=\Theta_{R}(g/L)=0.
\end{equation*}
For $R>0$ and $a\geq0$, set
\begin{equation*}
	\Phi_{R}(a)=\int_0^a\min\{\xi,R\}^{q-1}d\xi,\quad\Psi_{R}(t)=\int_\Omega \Phi_{R}(\mathfrak{U}(x,t))dx.
\end{equation*}
Testing \eqref{mb:normalized-equation} with $\varphi_{R}$, it follows from Steklov averaging argument that for any $-T\leq t_1<t_2\leq0,$
\begin{align*}
	&\Psi_{R}(t_2)-\Psi_{R}(t_1)+\Lambda\int_{t_1}^{t_2}\int_\Omega A_p(\nabla U):\nabla\varphi_{R}dxdt=\int_{t_1}^{t_2}\int_\Omega F\cdot\varphi_{R}dxdt,
\end{align*}
where $\Lambda$ is given in \eqref{mb:normalization}. This implies that
\begin{equation}\label{AE78}
	\Psi_{R}'(t)+\Lambda\int_\Omega A_p(\nabla U):\nabla\varphi_{R}dx=\int_\Omega F\cdot\varphi_{R}dx,
	\quad\text{for a.e. }t\in(-T,0).
\end{equation}
On $\{|U|>1/2\}$, it follows from a direct computation that
\begin{align*}
	&A_p(\nabla U):\nabla\varphi_{R}=
	|\nabla U|^{p-2}
	\Big(
	h_R'(|U|)|\nabla|U||^2
	+
	\frac{h_R(|U|)}{|U|}
	\bigl(
	|\nabla U|^2-|\nabla|U||^2
	\bigr)
	\Big)\geq0.
\end{align*}
On $\{|U|\le1/2\}$, we have $\nabla\varphi_{R}=0$.\ So the nonnegativity holds throughout $\Omega_T$. Combining this and \eqref{AE78}, we deduce
\begin{align*}
\Psi_{R}'(t)
\leq
\int_\Omega F\cdot\varphi_{R}dx
\leq
\int_\Omega
|F|\min\{\mathfrak{U},R\}^{q-1}dx.
\end{align*}
Note that
\begin{align*}
\Phi_{R}(a)
=
\begin{cases}
		\displaystyle
\frac{a^q}{q},
	&0\leq a\leq R,
	\\[3mm]
		\displaystyle
	\frac{R^q}{q}+R^{q-1}(a-R),
	&a\geq R,
\end{cases}
\end{align*}
which gives that
\begin{equation}\label{mb:seed-primitive-comparison}
	q\Phi_{R}(a)-\min\{a,R\}^q
	=
	qR^{q-1}(a-R)_+
	\ge0.
\end{equation}
Using \eqref{mb:seed-primitive-comparison}, we conclude that
\begin{align*}
	\Psi_{R}'(t)&\leq\int_\Omega |F(x,t)|\min\{\mathfrak{U},R\}^{q-1}dx\leq\|F(\cdot,t)\|_{L^q(\Omega)}\left(\int_\Omega \min\{\mathfrak{U},R\}^{(q-1)q'}dx\right)^{\frac{1}{q'}}\notag\\
	&\leq\! \|F(\cdot,t)\|_{L^q(\Omega)}\bigl(q\Psi_{R}(t)\bigr)^{1-1/q},\quad\Psi_{R}(-T)=0,
\end{align*}	
which shows that for $\varepsilon>0$, 
	\begin{align}\label{AE01}
	\frac{d}{dt}
	\bigl(q\Psi_{R}(t)+\varepsilon\bigr)^{1/q}
	\leq
	\|F(\cdot,t)\|_{L^q(\Omega)}.
	\end{align}
By letting $\varepsilon\rightarrow0$ and $R\to\infty$, we obtain from \eqref{mb:normalized-equation}--\eqref{mb:normalized-data}, \eqref{AE01} and integration by parts that
	\begin{align}\label{mb:seed}
		&\|\mathfrak{U}(\cdot,t)\|_{L^q(\Omega)}
		\leq
		\int_{-T}^{t}
		\|F(\cdot,\tau)\|_{L^q(\Omega)}\,d\tau
		\leq
		\frac{T^{1/p}}{L}\|\psi\|_{L^{p'}((-T,0);L^q(\Omega))}\leq \frac{\mathcal K_T}{L}
		\leq1,
		\notag\\
		&\esssup_{-T<t<0}
		\|w(\cdot,t)\|_{L^q(\Omega)}
		\leq
		|\Omega|^{1/q}+1,
		\quad
		w:=\max\{1,|U|\}\leq1+\mathfrak{U}.
	\end{align}
	
\noindent\noindent{\bf Step 2.}\ For $m\ge q>2$, $R\ge1$ and $s\geq0$, define 
	\begin{align}\label{AE20}
	\begin{cases}	
 w_R=\min\{w,R\},	\quad
			Z_R=w_R^{(m-2)/p}w,\quad \zeta(s)=\min\{1,(2s-1)_+\},\\
				\displaystyle
			\varphi_{m,R}
			=U\zeta(|U|)w_R^{m-2},
			\quad
			a_m=\frac{m+p-2}{p},
			\quad
			\gamma_m=\frac{m-1}{a_m},
		\end{cases}	
	\end{align}
where $w$ is defined in \eqref{mb:seed}. For $s\geq0$, denote
	\begin{equation*}
		\mathcal J_{m,R}(s)=\int_0^s\tau\zeta(\tau)\min\{\max\{1,\tau\},R\}^{m-2}d\tau.
	\end{equation*}
By a straightforward calculation, we obtain
\begin{equation}\label{AE05}
	\mathcal J_{m,R}(s)=
	\begin{cases}
		0,
		& 0\le s\le \tfrac12,\\[1mm]
		\displaystyle
		\frac{(2s-1)^2(4s+1)}{24},
		& \tfrac12<s<1,\\[2mm]
		\displaystyle
		\frac{5}{24}+\frac{s^m-1}{m},
		& 1\le s\le R,\\[2mm]
		\displaystyle
		\frac{5}{24}+\frac{R^m-1}{m}
		+\frac{R^{m-2}}{2}(s^2-R^2),
		& s>R.
	\end{cases}
\end{equation}	
Consequently, we deduce from \eqref{mb:normalized-data} and \eqref{AE05} that
	\begin{equation}\label{mb:entropy-control}
		w^2w_R^{m-2}
		\leq
		1+m\mathcal J_{m,R}(|U|),
		\quad
		\mathcal J_{m,R}(|U(\cdot,-T)|)=0,
	\end{equation}
where $w_{R}$ is defined in \eqref{AE20}. Note that
\begin{align*}
\zeta(|U|)w_R^{m-2}
=
\begin{cases}
	0,
	& 0\le|U|\le\tfrac12,\\[0.5mm]
	2|U|-1,
	& \tfrac12<|U|<1,\\[0.5mm]
	|U|^{m-2},
	& 1\le|U|\le R,\\[0.5mm]
	R^{m-2},
	& |U|>R.
\end{cases}
\end{align*}
Then $\zeta(|U|)w_R^{m-2}$ is nonnegative and nondecreasing in $|U|$.\ This, combined with the fact that $\nabla w=0$ on $\{|U|\le1\}$, leads to that
	\begin{align}\label{mb:diffusion-control}
		A_p(\nabla U):\nabla\varphi_{m,R}
		&\geq
		\mathbf1_{\{|U|>1\}}
		w_R^{m-2}|\nabla U|^p
		\geq
		w_R^{m-2}|\nabla w|^p,
	\end{align}
where $\mathbf{1}_{\{|U|>1\}}$ denotes the indicator function of the set $\{|U|>1\}$.	A direct calculation gives that
\begin{align*}
	|\nabla Z_R|^p
=&
\begin{cases}
	a_m^pw^{m-2}|\nabla w|^p,
	&1<w<R,
	\\
	R^{m-2}|\nabla w|^p,
	&w>R,
	\\
	0,
	&w\in\{1,R\},
\end{cases}
\notag\\
\leq&a_m^pw_R^{m-2}|\nabla w|^p,
\end{align*}	
where $Z_{R}$ is given in \eqref{AE20}. This, together with \eqref{mb:diffusion-control}, reads that
\begin{align}\label{AE06}
	A_p(\nabla U):\nabla\varphi_{m,R}\geq 	a_{m}^{-p}|\nabla Z_R|^p.
\end{align}	
Since $	1<\gamma_m<p,$ we have
	\begin{equation}\label{AE07}
		|\varphi_{m,R}|
		\leq
		ww_R^{m-2}
		\leq
		Z_R^{\gamma_m},
		\quad
		\frac{ww_R^{m-2}}{Z_R^{\gamma_m}}
		=
		\begin{cases}
			1,
			&w\le R,
			\\
			(w/R)^{1-\gamma_m}\le1,
			&w>R.
		\end{cases}
	\end{equation}
Then testing \eqref{mb:normalized-equation} with $\varphi_{m,R}$, we obtain from Steklov averaging argument and \eqref{mb:entropy-control} that for any $-T<t<0$,
\begin{align*}
	&\int_\Omega\mathcal J_{m,R}(|U|(x,t))dx+
	\Lambda\int_{-T}^{t}\int_\Omega
	A_p(\nabla U):\nabla\varphi_{m,R}dxd\tau\notag\\
	&=\int_{-T}^{t}\int_\Omega F\cdot\varphi_{m,R}dxd\tau.
\end{align*}
which, in combination with \eqref{AE06} and \eqref{AE07}, leads to that
	\begin{equation}\label{mb:tested-energy}
		\int_\Omega
		\mathcal J_{m,R}(|U|(x,t))dx
		+
		\frac{\Lambda}{a_m^p}
		\int_{-T}^{t}\int_\Omega
		|\nabla Z_R|^pdxd\tau
		\le
		\int_{-T}^{t}\int_\Omega
		|F|Z_R^{\gamma_m}dxd\tau.
	\end{equation}
Denote
	\begin{align*}
		\mathcal E_{m,R}&=\esssup_{-T<t<0}\int_\Omega w^2w_R^{m-2}dx+\Lambda\int_{-T}^{0}\int_\Omega|\nabla Z_R|^pdxdt,\notag\\
		\mathcal I_{m,R}&=\int_{-T}^{0}\int_\Omega|F|Z_R^{\gamma_m}dxdt.
	\end{align*}
Combining \eqref{mb:entropy-control} and \eqref{mb:tested-energy}, we deduce
	\begin{equation}\label{mb:basic-energy}
		\mathcal E_{m,R}\leq|\Omega|+(m+a_m^p)\mathcal I_{m,R}\leq\max\{|\Omega|,2\}m^p\bigl(1+\mathcal I_{m,R}\bigr).
	\end{equation}
Remark that for any finite $R$, the energy $\mathcal E_{m,R}$ is finite.\ To be specific, using the fact that
	\begin{align*}
	w^2w_R^{m-2}
	\leq R^{m-2}(1+|U|^2),
	\quad
	|\nabla Z_R|^p
	\leq a_m^pR^{m-2}|\nabla U|^p,
	\end{align*}
we obtain	
\begin{align*}
	&\mathcal E_{m,R}
	=
	\operatorname*{ess\,sup}_{-T<t<0}
	\int_\Omega w^2w_R^{m-2}\,dx
	+
	\Lambda\int_{-T}^{0}\int_\Omega
	|\nabla Z_R|^p\,dx\,dt\\
	&\leq\!
	R^{m-2}
	\Big(
	|\Omega|
	+
	\operatorname*{ess\,sup}_{-T<t<0}
	\|U(\cdot,t)\|_{L^2(\Omega)}^2
	\Big)+
	\Lambda a_m^pR^{m-2}
	\int_{-T}^{0}\int_\Omega
	|\nabla U|^pdxdt<\infty.
\end{align*}	
	
\noindent\noindent{\bf Step 3.}\ Let
	\begin{equation*}
		\delta_q=\frac1n-\frac1q>0,\quad\theta=1+\frac12\min\{p-1,1,p'\delta_q\}>1.
	\end{equation*}	
	For $r\ge q$, define
	\begin{equation*}
		m=\theta r,\quad Y_r=\max\Big\{1,\esssup_{-T<t<0}\|w(\cdot,t)\|_{L^r(\Omega)}\Big\},
	\end{equation*}
where $w$ is defined by \eqref{mb:seed}. The starting estimate in \eqref{mb:seed} gives $Y_q<\infty$. So we can assume that $Y_{r}<\infty$ for some $r\geq q$. Then we deduce
	\begin{equation}\label{mb:lower-norm}
		\|Z_R(\cdot,t)\|_{L^{r/a_m}(\Omega)}
		\le
		Y_r^{a_m},
		\quad
		\frac{r}{a_m}
		=
		\frac{p}{\theta+(p-2)/r}>1,
	\end{equation}
where we also used the fact that
	\begin{align*}
	0<\theta+\frac{p-2}{r}
	\le
	\begin{cases}
		\theta\le(p+1)/2<p,
		&\text{if }1<p<2,
		\\
		3/2+(p-2)/q\le(p+1)/2<p,
		&\text{if } p\geq2.
	\end{cases}
	\end{align*}
Let $\vartheta_r$ be determined by
	\begin{equation}\label{mb:gn-relation}
		\frac1{\gamma_mq'}
		=
		\vartheta_r\left(\frac1p-\frac1n\right)
		+(1-\vartheta_r)\frac{a_m}{r},
		\quad
		\chi_r=\gamma_m\vartheta_r.
	\end{equation}
	Since $a_m\gamma_m=m-1$, it follows from \eqref{mb:gn-relation} that
	\begin{equation}\label{mb:chi}
		\chi_r=\frac{\theta-1+1/q-1/r}{(\theta-1)/p+1/n+(p-2)/(pr)}.
	\end{equation}
The numerator is positive, and the denominator minus the numerator is
	\begin{equation}\label{mb:chi-gap}
		\delta_q-\frac{\theta-1}{p'}+\frac{2}{p'r}\geq\frac{\delta_q}{2}>0.
	\end{equation}
	Then we have
	\begin{equation*}
		0<\chi_r<1,\quad
		0<\vartheta_r=\chi_r/\gamma_m<1.
	\end{equation*}
Utilizing the Gagliardo--Nirenberg inequality, we have 
	\begin{align*}
		\|Z_R\|_{L^{\gamma_mq'}(\Omega)}
		&\leq\! C\|\nabla Z_R\|_{L^p(\Omega)}^{\vartheta_r}\|Z_R\|_{L^{r/a_m}(\Omega)}^{1-\vartheta_r}+C\|Z_R\|_{L^{r/a_m}(\Omega)},
	\end{align*}	
which, combined with \eqref{mb:lower-norm},	shows that
\begin{align}\label{mb:gn}
		\|Z_R\|_{L^{\gamma_mq'}(\Omega)}^{\gamma_m}&\leq\! C\|\nabla Z_R\|_{L^p(\Omega)}^{\chi_r} Y_r^{m-1-a_m\chi_r}+CY_r^{m-1}.
	\end{align}
Remark that	the constant in \eqref{mb:gn} can be chosen independently of $r\ge q$.\ We verify this uniformity with $n,p,q,\theta$ fixed and $m=\theta r$. To give uniform bounds over the whole range $r\ge q$, set
\begin{align*}
c_{\ast}=\frac{\theta-1}{p}+\frac1n+\frac{(p-2)_+}{pq},\quad(p-2)_+=\max\{p-2,0\}.
\end{align*}
The denominator in \eqref{mb:chi} is bounded above by $c_{\ast}$. Then it follows from \eqref{mb:chi} and \eqref{mb:chi-gap} that
\begin{align*}
0<
\frac{\theta-1}{c_{\ast}}
\le\chi_r
\le
1-\frac{\delta_q}{2c_{\ast}}
<1.
\end{align*}
In light of $\vartheta_r=\chi_r/\gamma_m$, $1<\gamma_m<p$ and $r\geq q$, we deduce
\begin{align*}
0<
\frac{\theta-1}{pc_{\ast}}
\le\vartheta_r
\le
1-\frac{\delta_q}{2c_{\ast}}
<1,
\end{align*}
and
\begin{align*}
\frac{\gamma_mq'}{r/a_m}=q'\left(\theta-\frac1r\right)
\geq1+q'(\theta-1)>1,\quad
\gamma_mq'\leq pq'<\infty.
\end{align*}
Since $r\ge q>2$ and
$\theta-1\le\frac12\min\{p-1,1\}$, we have
\begin{align*}
0<
\theta+\frac{p-2}{r}
\le
1+\frac12\min\{p-1,1\}
+\frac12(p-2)_+
=
\frac{p+1}{2},
\end{align*}
which implies that
\begin{align*}
\frac{r}{a_m}
=
\frac{p}{\theta+(p-2)/r}
\geq
\frac{2p}{p+1}
>1.
\end{align*}
If $p<n$, the target exponents also satisfy
\begin{align*}
\gamma_mq'\le pq'<\frac{np}{n-p}.
\end{align*}
If $p\ge n$, all target exponents remain bounded by
the fixed finite number $pq'$. Hence the interpolation parameters remain in a compact admissible range, and the Gagliardo--Nirenberg constant
can be chosen uniformly in $r$.
	
\noindent\noindent{\bf Step 4.}\ By \eqref{mb:normalized-equation}, \eqref{mb:gn} and H\"older's inequality, we derive
	\begin{align*}
		\mathcal I_{m,R}\leq& \|\psi\|_{L^{p'}((-T,0);L^q(\Omega))}L^{-1}\left(\int_{-T}^{0}\|Z_R\|_{L^{\gamma_mq'}(\Omega)}^{\gamma_mp}dt
		\right)^{1/p}\notag\\
		\leq& C\mathcal K_TL^{-1}\left(\int_{-T}^{0}\int_\Omega|\nabla Z_R|^pdxdt\right)^{\chi_r/p}Y_r^{m-1-a_m\chi_r}+C\mathcal K_TL^{-1}Y_r^{m-1}
		\notag\\
		\leq& C\mathcal K_TL^{-1}\Lambda^{-\chi_r/p}\mathcal E_{m,R}^{\chi_r/p}Y_r^{m-1-a_m\chi_r}+C\mathcal K_TL^{-1}Y_r^{m-1}.
	\end{align*}
For notational convenience, write
	\begin{equation*}
		c_{r}=1+\frac{(p-2)\chi_r}{p}
		\geq
		\begin{cases}
			2/p',&1<p<2,\\
			1,&p\geq2,
		\end{cases}
	\end{equation*}
where $\chi_{r}$ is given in \eqref{mb:chi}. Then we have $\mathcal K_TL^{-1}\Lambda^{-\chi_r/p}=\mathcal K_TL^{-c_{r}}.$ Since
	\begin{align*}
	L\geq1,\quad L\geq\mathcal K_T^{\max\{1,p'/2\}},\quad\max\{1,p'/2\}c_{r}\geq1,
	\end{align*}
	we obtain
	\begin{align*}
	\mathcal K_TL^{-c_{r}}
	\leq
	\begin{cases}
		\mathcal K_T\leq1,
		&\text{if }\mathcal K_T\leq1,\\
		\mathcal K_T^{1-\max\{1,p'/2\}c_{r}}\leq1,
		&\text{if }\mathcal K_T\geq1.
	\end{cases}
	\end{align*}
It then follows that
	\begin{equation*}
		\mathcal I_{m,R}\leq\! C\mathcal E_{m,R}^{\chi_r/p}Y_r^{m-1-a_m\chi_r}+CY_r^{m-1}.
	\end{equation*}
Inserting this into \eqref{mb:basic-energy}, we deduce
\begin{align}\label{AE08}
	\mathcal E_{m,R}\leq\! Cm^p\bigl(1+\mathcal E_{m,R}^{\chi_r/p}Y_r^{m-1-a_m\chi_r}+Y_r^{m-1}\bigr).
\end{align}
From Young's inequality, we obtain
	\begin{align}\label{AE09}
		Cm^p
		\mathcal E_{m,R}^{\chi_r/p}
		Y_r^{m-1-a_m\chi_r}
		&\leq\!
		\tfrac12\mathcal E_{m,R}
		+
		Cm^{p^2/(p-\chi_r)}
		Y_r^{p(m-1-a_m\chi_r)/(p-\chi_r)}.
	\end{align}
By a direct computation, we obtain that $\frac{p^2}{p-\chi_r}\leq pp',$ and
	\begin{equation}\label{AE10}
			0<\frac{pa_m(\gamma_m-\chi_r)}{p-\chi_r}=\frac{p(m-1-a_m\chi_r)}{p-\chi_r}
			=m-1-\frac{(p-1)\chi_r}{p-\chi_r}<m-1.
	\end{equation}
In light of $Y_r\ge1$, it follows from \eqref{AE08}, \eqref{AE09} and \eqref{AE10} that
	\begin{equation}\label{mb:absorbed}
		\mathcal E_{m,R}\leq\! Cm^{pp'}Y_r^{m-1}.
	\end{equation}
Since the right hand side of \eqref{mb:absorbed} is independent of $R$, we obtain
	\begin{equation*}
		\esssup_{-T<t<0}\int_\Omega w^{m}dx\leq\! Cm^{pp'}Y_r^{m-1},
	\end{equation*}
which yields that		
\begin{equation}\label{mb:remove-cap}
		Y_m\leq\!\big(Cm^{pp'}\big)^{1/m}Y_r^{1-1/m}\leq\!\big(Cm^{pp'}\big)^{1/m}Y_r.
	\end{equation}
For $j\geq0$, let $r_j=q\theta^j$. Starting from \eqref{mb:seed} and iterating \eqref{mb:remove-cap}, we derive
	\begin{equation*}
		Y_{r_j}\leq Y_q\prod_{i=1}^{j}\big(Cr_i^{pp'}\big)^{1/r_i},\quad Y_q\leq|\Omega|^{1/q}+1.
	\end{equation*}
	The product converges because
	\begin{equation*}
		\sum_{i=1}^{\infty}\frac1{r_i}
		=
		\frac1{q(\theta-1)},
		\quad
		\sum_{i=1}^{\infty}\frac{\log r_i}{r_i}
		=
		\frac{\log q}{q(\theta-1)}
		+
		\frac{\theta\log\theta}{q(\kappa-1)^2}.
	\end{equation*}
	Consequently, we obtain
	\begin{equation*}
		\|U\|_{L^\infty(\Omega_T)}
		\le
		\|w\|_{L^\infty(\Omega_T)}
		=
		\lim_{j\to\infty}
		\|w\|_{L^{r_j}(\Omega_T)}
		\le
		\limsup_{j\to\infty}
		T^{1/r_j}Y_{r_j}
		\le C.
	\end{equation*}
This proves \eqref{mb:bound}.
\end{proof}

For $g\in W^{1-1/p,p}(\partial\Omega;\mathbb R^N)\cap L^\infty(\partial\Omega;\mathbb R^N),$ it follows from the Sobolev trace theorem that there exists $H\in W^{1,p}(\Omega;\mathbb R^N)$ such that
\begin{equation}\label{eq:extension-H}
	\operatorname{Tr}H=g,
	\quad
	\|H\|_{W^{1,p}(\Omega)}
	\leq\!
	C\|g\|_{W^{1-1/p,p}(\partial\Omega)},
\end{equation}
where $\operatorname{Tr}$ is the trace operator.\ For simplicity, write $\mathscr{G}=\|g\|_{L^\infty(\partial\Omega)}$.\ Define the radial projection onto $\overline{B_{\mathscr{G}}(0)}\subset\mathbb R^N$ by
\begin{equation*}
	\Pi_{\mathscr{G}}(z)=
	\begin{cases}
		z,&\text{if }|z|\leq \mathscr{G},\\[0.5mm]
		\displaystyle \mathscr{G}\frac{z}{|z|},&\text{if }|z|>\mathscr{G}.
	\end{cases}
\end{equation*}
The projection satisfies that for $z,z_{1},z_{2}\in\mathbb{R}^{N},$
\begin{align*}
\Pi_{\mathscr{G}}(0)=0,\quad|\Pi_{\mathscr{G}}(z)|\leq\min\{|z|,\mathscr{G}\},\quad|\Pi_{\mathscr{G}}(z_1)-\Pi_{\mathscr{G}}(z_2)|\leq|z_1-z_2|.
\end{align*}
Moreover, for almost every $z\in\mathbb R^N$, we have
\begin{align*}
D\Pi_{\mathscr{G}}(z)=
\begin{cases}
	I_N,&|z|<\mathscr{G},\\[1mm]
	\displaystyle
	\frac{\mathscr{G}}{|z|}
	\left(I_N-\frac{z\otimes z}{|z|^2}\right),
	&|z|>\mathscr{G},
\end{cases}
\end{align*}
which leads to that
\begin{align*}
\|D\Pi_{\mathscr{G}}(z)\|_{\mathrm{op}}:=\sup_{\substack{\xi\in\mathbb R^N\\|\xi|=1}}
|D\Pi_{\mathscr{G}}(z)\xi|\leq1.
\end{align*}
Define $G=\Pi_{\mathscr{G}}(H)$. By the Sobolev chain rule and the trace formula for Lipschitz compositions, we deduce
\begin{align*}
	\operatorname{Tr}G
	&=\Pi_{\mathscr{G}}(\operatorname{Tr}H)
	=\Pi_{\mathscr{G}}(g)=g,\quad\|G\|_{L^\infty(\Omega)}
	\leq \mathscr{G}=\|g\|_{L^\infty(\partial\Omega)},\quad|G|\le|H|,
\end{align*}
and
\begin{align*}
	|\nabla G|^2=&\sum_{i=1}^{n}|\partial_{x_i}G|^2=\sum_{i=1}^{n}
	|D\Pi_{\mathscr{G}}(H)\partial_{x_i}H|^2\\
	\leq&\|D\Pi_{\mathscr{G}}(H)\|_{\mathrm{op}}^2\sum_{i=1}^{n}|\partial_{x_i}H|^2\leq|\nabla H|^2.
\end{align*}
Consequently, it follows that
\begin{align*}
	\|G\|_{W^{1,p}(\Omega)}^p=\|G\|_{L^p(\Omega)}^p+\|\nabla G\|_{L^p(\Omega)}^p\leq\|H\|_{W^{1,p}(\Omega)}^p.
\end{align*}
Combining this with \eqref{eq:extension-H}, we obtain
\begin{align}\label{AE12}
			\operatorname{Tr}G=g,\quad\|G\|_{L^\infty(\Omega)}
			\leq\|g\|_{L^\infty(\partial\Omega)},\quad
			\|G\|_{W^{1,p}(\Omega)}
			\leq C\|g\|_{W^{1-1/p,p}(\partial\Omega)},		
\end{align}
where $C=C(\Omega,n,p).$

Using \eqref{AE12}, a direct application of the proof of Theorem 2.5 in \cite{LZ202601} gives the following global $L^{p}_{t}W^{1,p}$ estimates. 
\begin{lemma}\label{thm03}
Set $p>1$, $n\geq2$ and $N\geq1$.\ Assume that $u:\Omega_T\to\mathbb R^N$ solves \eqref{PO001}.\ Then we have

$(i)$ for the Dirichlet case,
\begin{align*}
&\|u\|_{L^{p}((-T,0);W^{1,p}(\Omega))}\notag\\
&\leq\! C\left(\big(\|\phi\|_{L^{\infty}(\Omega)}+\|g\|_{L^{\infty}(\partial \Omega)}\big)^{\frac{2}{p}}+\|u\|_{L^{\infty}(\Omega_{T})}+\|g\|_{L^{\infty}(\partial \Omega)}\right)\notag\\
&\quad+C\Big(\|g\|_{W^{1-\frac{1}{p},p}(\partial \Omega)}+\|\psi\|_{L^{\frac{p}{p-1}}(\Omega_{T})}^{\frac{1}{p-1}}\Big);
\end{align*}

$(ii)$ for the homogeneous Neumann case,
\begin{align*}
&\|u\|_{L^{p}((-T,0);W^{1,p}(\Omega))}\leq\! C\Big(\|\phi\|_{L^{\infty}(\Omega)}^{\frac{2}{p}}+\|u\|_{L^{\infty}(\Omega_{T})}+\|\psi\|_{L^{\frac{p}{p-1}}(\Omega_{T})}^{\frac{1}{p-1}}\Big),
\end{align*}
where $C=C(n,p)$.
	
\end{lemma}

For simplicity, write
\begin{equation}\label{AE23}
	\mathcal Q_1=\|u\|_{L^\infty(\Omega_T)},\quad
	\mathcal Q_2=\|\nabla u\|_{L^p(\Omega_T)},\quad
	\mathcal Q_3=\|\psi\|_{L^{p'}((-T,0);L^q(\Omega))}.
\end{equation}
We next establish the following temporal H\"older estimates with values in $L^2$.
\begin{theorem}\label{thm10}
Fix $p\in(1,2)\cup(2,\infty)$, $n\geq2$ and $N\geq1$.\ Let $u:\Omega_T\to\mathbb R^N$ satisfy \eqref{PO001}.\ Then for $0<\delta<\min\{1,T\}$, we obtain that for any $t,s\in [-T+\delta,0]$,
	\begin{equation}\label{eq:timeinput}
		\|u(\cdot,t)-u(\cdot,s)\|_{L^2(\Omega)} \leq\! C\big(\mathcal Q_1+\mathcal Q_2^{p/2}+\mathcal Q_3\big)\delta^{-1/p}|t-s|^{1/(p+1)},
	\end{equation}
where $C=C(p,T,|\Omega|)$ and $\mathrm{Q}_{i}$, $i=1,2,3$ are specified in \eqref{AE23}.
\end{theorem}

\begin{remark}
Recent advances in temporal regularity for the corresponding scalar equations include $L^\infty$-valued temporal Lipschitz estimates for bounded nonnegative time-independent forcing terms \cite[Theorem~4.1]{HLZ202601} ($1<p<2$) and \cite[Theorem~3.1]{HLZ202602} ($p>2$), $L^\infty$-valued temporal H\"older estimates for finitely integrable gradient-independent forcing terms throughout the supercritical singular and full degenerate ranges \cite[Theorem~1.3]{LZ202601}, and $L^2$-valued temporal H\"older estimates for more general gradient-dependent lower-order terms \cite[Theorem~1.7]{LZ202602}.
\end{remark}

\begin{proof}[Proof of Theorem \ref{thm10}]
 For $0<\delta<\min\{1,T\}$ and $-T+\delta\leq t_1<t_2\leq 0$, write $h=t_2-t_1$. We first assume that $h\leq (\delta/2)^{(p+1)/p}$. For $\tau\in[a,t_{1}]$, set
\begin{align}\label{AE18}
\ell=h^{\frac{p}{p+1}},\quad a=t_1-\ell,\quad
\lambda=\Big(1+\frac{h}{\ell}\Big)^{\frac{1}{p-2}},\quad
S_{\lambda}(\tau)=a+\lambda^{p-2}(\tau-a).
\end{align}
Then $a\geq -T+\delta/2$, $S_{\lambda}(a)=a$, $S_{\lambda}(t_1)=t_2$. Since $0<\frac{h}{\ell}\leq1,$ we deduce
\begin{align}\label{AE15}
	\min\big\{1,2^{\frac{1}{p-2}}\big\}\leq\lambda\leq\max\big\{1,2^{\frac{1}{p-2}}\big\},\quad |\lambda-1|\leq C_{p}\frac{h}{\ell},
\end{align}	
where $C_{p}=\max\big\{|p-2|^{-1},\big|2^{\frac{1}{p-2}}-1\big|\big\}\rightarrow\infty$, as $p\rightarrow2.$ For $\tau\in[a,t_{1}]$ and $x\in\Omega$, define 
\begin{align*}
\hat u(x,\tau)=\lambda u(x,S_{\lambda}(\tau)),\quad v(x,\tau)=\hat u(x,\tau)-u(x,\tau). 
\end{align*}
Then we obtain
\begin{align}\label{E10}
\hat{u}(x,t_{1})=\lambda u(x,t_{2}),\quad	\hat{u}(x,a)=\lambda u(x,a).
\end{align}	
Denote $J=A_p(\nabla\hat u)-A_p(\nabla u)$ and
\begin{align*}
	\mathcal{F}(x,\tau)=\lambda^{p-1}b(x,S_{\lambda}(\tau),\lambda^{-1}\hat{u},\lambda^{-1}\nabla\hat{u})-b(x,\tau,u(x,\tau),\nabla u(x,\tau)).	
\end{align*}	
Hence $v$ solves
\begin{equation}\label{E09}
	\begin{cases}
		\partial_{\tau}v-\mathrm{div}J=\mathcal{F},&\text{in }\Omega\times(a,t_{1}],\\
		v=(\lambda-1)g(x)\;\,\text{or}\;\,
		J\nu=0,&\text{on }\partial \Omega\times(a,t_{1}],\\
		v(x,a)=(\lambda-1) u(x,a),&\text{in } \Omega.
	\end{cases}
\end{equation}
A direct calculation together with \eqref{AE15} gives that
\begin{align}\label{AE16}
\begin{cases}	
\|\nabla\hat u\|_{L^{p}(\Omega\times(a,t_{1}))}^p=\lambda^2\|\nabla u\|_{L^{p}(a,t_{2})}^p,\quad
	\|J\|_{L^{p'}(\Omega\times(a,t_1))}\leq\! C(p)\mathcal Q_2^{p-1},\\[1mm]
	\|\mathcal{F}\|_{L^{p'}((a,t_1);L^2(\Omega))}
	\leq\! C(p) |\Omega|^{1/2-1/q}\mathcal Q_3.
\end{cases}	
\end{align}
Write
\begin{align*}
\mathcal{B}(x)=
\begin{cases}
(\lambda-1)T^{-1}\int_{-T}^0 u(x,s)ds,&\text{for the Dirichlet case},\\
0,&\text{for homogeneous Neumann case.}	
\end{cases}		
\end{align*}	
In the Dirichlet case, we have $\operatorname{Tr}\mathcal{B}=(\lambda-1)g=\operatorname{Tr}v$, where $\operatorname{Tr}$ stands for the trace operator. In both cases, we have from Jensen's inequality that
\begin{align}\label{AE17}
	\|\mathcal{B}\|_{L^2(\Omega)}\le |\lambda-1||\Omega|^{1/2}\mathcal Q_1,\quad
	\|\nabla \mathcal{B}\|_{L^p(\Omega)}\leq|\lambda-1|T^{-1/p}\mathcal Q_2.
\end{align}
Testing \eqref{E09} with $v-\mathcal{B}$, it follows from a standard Steklov averaging argument that for any $b\in[a,t_{1}],$
\begin{align*}
	&\frac12\|v(\cdot,b)-\mathcal{B}\|_{L^2(\Omega)}^2+\int_{a}^{b}\int_\Omega J:\nabla vdxd\tau\notag\\
	&=\frac12\|(\lambda-1)u(\cdot,a)-\mathcal{B}\|_{L^2(\Omega)}^2+\int_a^b\!\int_\Omega \mathcal{F}\cdot(v-\mathcal{B})dxd\tau+\int_a^b\int_\Omega J:\nabla \mathcal{B}dxd\tau.
\end{align*}
For brevity, write 
$$Z=\sup_{a\le b\le t_1}\|v(\cdot,b)-\mathcal{B}\|_{L^2(\Omega)}.$$
From Chapter 12 in \cite{L2019}, we know $J:\nabla v\geq0$. This, combined with \eqref{AE16}--\eqref{AE17} and H\"older's inequality, gives that
\begin{align}\label{AE21}
	Z^2\leq\! C|\lambda-1|^2|\Omega|\mathcal Q_1^2+C\ell^{1/p}|\Omega|^{1/2-1/q}\mathcal Q_3 Z+C|\lambda-1|(\ell/T)^{1/p}\mathcal Q_2^p,
\end{align}
where $C=C(p).$ From \eqref{AE18} and \eqref{E10}, we derive that $h/\ell=\ell^{1/p}=h^{1/(p+1)}$, and
\begin{align*}
u(x,t_2)-u(x,t_1)=\lambda^{-1}(v(x,t_1)-\mathcal{B}+\mathcal{B}-(\lambda-1)u(x,t_1)). 
\end{align*}
It then follows from \eqref{AE15}, \eqref{AE21} and Young's inequality that for $-T+\delta\leq t_1<t_2\leq 0$,
\begin{align*}
\|u(\cdot,t_2)-u(\cdot,t_1)\|_{L^2(\Omega)}
\le& Ch^{1/(p+1)}
\big(|\Omega|^{1/2}\mathcal Q_1+|\Omega|^{1/2-1/q}\mathcal Q_3+T^{-1/(2p)}\mathcal Q_2^{p/2}\big)\notag\\
\leq&C(p,T,|\Omega|)\big(\mathcal Q_1+\mathcal Q_3+\mathcal Q_2^{p/2}\big)h^{1/(p+1)},
\end{align*}
where we also utilized the fact that
\begin{align*}
	\|\mathcal{B}-(\lambda-1)u(\cdot,t_1)\|_{L^2(\Omega)}
	\leq& \|\mathcal{B}\|_{L^2(\Omega)}+|\lambda-1|\|u(\cdot,t_1)\|_{L^2(\Omega)} \\
	\leq& 2|\lambda-1||\Omega|^{1/2}\mathcal Q_1 \leq C(p) h^{1/(p+1)}|\Omega|^{1/2}\mathcal Q_1.
\end{align*}

On the other hand, for $h>(\delta/2)^{(p+1)/p}$, we directly obtain
\begin{align*}
\|u(\cdot,t_2)-u(\cdot,t_1)\|_{L^2(\Omega)}\leq\!2|\Omega|^{1/2}\mathcal Q_1\leq\!2|\Omega|^{1/2}\mathcal Q_1 (\delta/2)^{-1/p}h^{1/(p+1)}.	
\end{align*}	
These two above estimates prove \eqref{eq:timeinput}.

\end{proof}

\section{Spatial Campanato estimate for the homogeneous system}\label{SEC003}
Define
\begin{align*}
\mathcal C_\rho=B_\rho\times(-\rho,0],\quad 0<\rho\leq1.
\end{align*}
For $n\ge 2$, $N\ge 1$, $1<p<\infty$, suppose that
\begin{align}\label{AE25}
v\in C([-1,0];L^2(B_1;\mathbb R^N))
\cap L^p((-1,0);W^{1,p}(B_1;\mathbb R^N))
\end{align}
solves
\begin{align}\label{AE26}
\partial_t v
-\operatorname{div}\left(
|\nabla v|^{p-2}\nabla v
\right)=0,
\quad\text{in }B_1\times(-1,0],
\end{align}
in the weak sense.\ We now establish a spatial oscillation decay estimate that is uniform in time.
\begin{lemma}\label{lem006}
For $n\ge2$, $N\ge1$ and $1<p<\infty$, let $v:\mathcal C_1\to\mathbb R^N$ satisfy \eqref{AE25}--\eqref{AE26} with $\|v\|_{L^\infty(\mathcal C_1)}\leq M$. Then we have
	\begin{equation}\label{AE43}
		\operatorname*{ess\,sup}_{-1/2<t<0}
		\|\nabla v(\cdot,t)\|_{L^{2n}(B_{1/2})}
		\leq\! C(n,p)\bigl(1+M^{\max\{p/2,2/p\}}\bigr).
	\end{equation}
	In particular, for $0<\rho\le1/2$ and $-1/2\leq t\le0$,
	\begin{equation}\label{AE112}
		\inf_{c\in\mathbb R^N}\bigg(\frac1{|B_\rho|}\int_{B_\rho}|v(x,t)-c|^2dx\bigg)^{1/2}
		\leq\! C(n,p)\bigl(1+M^{\max\{p/2,2/p\}}\bigr)\rho^{1/2}.
	\end{equation}
\end{lemma}
\begin{remark}
For every $p>1$, the local $L^\infty$ gradient estimate in \cite[Theorem~1.1, (1.3)]{BDGLS2026} gives stronger interior regularity than the $L^{2n}$ time-slice bound in \eqref{AE43}, even for spatially H\"older continuous coefficients.\ Here we give a direct proof for the constant-coefficient system and stop at $2n$, since this exponent already yields the desired $\rho^{1/2}$ decay in \eqref{AE112}. For $p\ge2$, the proof uses a finite Moser-type iteration.\ For $1<p<2$, the space--time $L^{2n}$ estimate needed in the proof is already contained in \cite[Lemma~3.3]{BDGLS2026}.\ Our alternative proof of this estimate also uses integration by parts in space to recover a factor of the solution itself. Its boundedness then reduces the estimate of the $2n$-th power integral of the gradient to a term involving the Hessian and terms involving lower powers of the gradient. Our proof differs in how we split the gradient weight in the Hessian term. For the target exponent $m=2n$, the weight multiplying $|D^2u|^2$ in \cite[proof of Lemma~3.3, (3.7)--(3.8)]{BDGLS2026} contains the factor $|Du|^{m-p-1}$, whereas in our proof we lower the exponent of this factor by one, to $m-p-2$.\ This choice allows us to bound the higher gradient integral directly in terms of the lower one.\ No further iteration over nested cylinders is needed for this estimate.\ More precisely, in the proof of \cite[Lemma~3.3]{BDGLS2026}, the authors apply H\"older's inequality on the outer cylinder to estimate the lower powers of $|Du|$ on the right-hand side of \cite[Eq.~(3.9)]{BDGLS2026}. After Young's inequality, the $m$-th power integral still appears on the outer cylinder and is removed by iteration. In our proof, the same integral appears on both sides, so the term on the right can be absorbed directly.

\end{remark}

\begin{proof}[Proof of Lemma \ref{lem006}]
\noindent\noindent{\bf Step 1.}\ For $0<\mu\leq1$ and $Q\in\mathbb R^{N\times n}$, let 
\begin{align*}
A_{p}^{(\mu)}(Q)=(\mu^2+|Q|^2)^{(p-2)/2}Q.
\end{align*} 
Consider
	\begin{align}\label{AE27}
	\begin{cases}	
	\partial_{t}v_\mu-\Div A_{p}^{(\mu)}(\nabla v_\mu)=0,&\text{in }\mathcal{C}_{1},\\
	v_\mu=v,& \text{on }\partial_{pa}\mathcal C_1 ,
	\end{cases}
	\end{align}
where $\partial_{pa}\mathcal C_1$ represents the parabolic boundary of $\mathcal{C}_{1}$.\ Let $\Psi(z)=\tfrac12(|z|-M)_+^2$. Its gradient vanishes on $\{|z|\le M\}$, so $\nabla\Psi(v_\mu)$ has zero lateral trace.\ Write $P=(P_{1},...,P_{n})=\nabla v_{\mu}$.\ Testing \eqref{AE27} with $\nabla\Psi(v_\mu)$, we have from time Steklov averaging and convexity of $\Psi$ that for $-1<\tau\le0$,
\begin{align*}
	0\leq\int_{B_1}\Psi(v_\mu(x,\tau))dx
	\leq -\int_{-1}^{\tau}\!\int_{B_1}
	(\mu^2+|\nabla v_\mu|^2)^{\frac{p-2}{2}}
	\sum_{i=1}^n \nabla^2\Psi(v_\mu)[P_i,P_i]dxdt\leq0,
\end{align*}
where $\nabla^2\Psi(v_\mu)[P_i,P_i]:= P_i\cdot\bigl(\nabla^2\Psi(v_\mu)P_i\bigr)$ denotes the Hessian quadratic form of $\Psi$ at $v_\mu$
evaluated on $P_i$. Thus $|v_\mu|\leq M$.
	
If $1<p<2$, we have $(\mu^2+|P|^2)^{(p-2)/2}\le\mu^{p-2}$, and hence
\begin{align}\label{AE101}
A_{p}^{(\mu)}(P):P=(\mu^2+|P|^2)^{p/2}-\mu^2(\mu^2+|P|^2)^{(p-2)/2}\geq |P|^p-\mu^p.
\end{align}
If $p\ge2$, then
\begin{align}\label{AE102}
A_{p}^{(\mu)}(P):P=(\mu^2+|P|^2)^{(p-2)/2}|P|^2\geq |P|^p.
\end{align}
Moreover, for every $p>1$, the bound $|P|\le(\mu^2+|P|^2)^{1/2}$ gives that
\begin{align}\label{AE103}
|A_{p}^{(\mu)}(P)|=&(\mu^2+|P|^2)^{(p-2)/2}|P|\leq (\mu^2+|P|^2)^{(p-1)/2}\notag\\
 \leq&2^{(p-1)/2}\max\{\mu^{p-1},|P|^{p-1}\}.
\end{align}
Consequently, for $0<\mu\le1$, we obtain from \eqref{AE101}, \eqref{AE102} and \eqref{AE103} that
\begin{align}\label{AE28}
A_{p}^{(\mu)}(P):P\geq |P|^p-1,\quad|A_{p}^{(\mu)}(P)|\leq 2^{(p-1)/2}\bigl(1+|P|^{p-1}\bigr).
\end{align}
Choose $\eta\in C_0^\infty(B_1)$ and $\zeta\in C^\infty([-1,0])$
such that
\begin{align*}
0\leq \eta,\zeta\leq 1,\quad
\eta\equiv 1 \;\,\text{on } B_{7/8},\quad
\zeta(t)=
\begin{cases}
	0, & -1\leq t\leq -15/16,\\
	1, & -7/8\leq t\leq 0.
\end{cases}
\end{align*}
Testing the equation in \eqref{AE27} with $\zeta\eta^p v_\mu$ and using temporal Steklov averaging, we obtain
\begin{align}\label{AE29}
	&\frac12\int_{B_1}\eta^p|v_\mu(x,0)|^2dx
	+\int_{\mathcal C_1}\zeta\eta^p
	A_{p}^{(\mu)}(\nabla v_\mu):\nabla v_\mu dxdt\notag\\
	&=\frac12\int_{\mathcal C_1}\partial_{t}\zeta\eta^p|v_\mu|^2dxdt
	-p\int_{\mathcal C_1}\zeta\eta^{p-1}
	A_{p}^{(\mu)}(\nabla v_\mu):(v_\mu\otimes\nabla_x\eta)dxdt,
\end{align}
where $\otimes$ denotes the tensor product of vectors. Since $|v_\mu|\le M$, we have
\begin{align}\label{AE30}
\int_{\mathcal C_1}\partial_{t}\zeta\eta^p|v_\mu|^2dxdt\leq\! |B_1|\|\partial_{t}\zeta\|_{L^1(-1,0)}M^2.
\end{align}	
 For the second term on the right hand side of \eqref{AE29}, we have from \eqref{AE28} and Young's inequality that for every $\tau>0$,
\begin{align}\label{AE31}
	M\eta^{p-1}|\nabla\eta||A_{p}^{(\mu)}(P)|
	\leq& 2^{(p-1)/2} M|\nabla\eta|
	+2^{(p-1)/2}(\eta|P|)^{p-1}M|\nabla\eta|\notag\\
	\leq& \tau\eta^p|P|^p
	+C(p,\tau)\bigl(1+M^p|\nabla\eta|^p\bigr).
\end{align}
Taking $P=\nabla v_\mu$, $\tau=1/(2p)$ and using $A_{p}^{(\mu)}(P):P\ge |P|^p-1$, we obtain from \eqref{AE29}, \eqref{AE30} and \eqref{AE31} that
\begin{align*}
\int_{\mathcal C_1}\zeta\eta^p|\nabla v_\mu|^pdxdt\leq\! C(n,p)(1+M^2+M^p),
\end{align*}
which, together with the fact that $\zeta\eta^p=1$ on $\mathcal C_{7/8}$ and $0<\mu\leq1$, shows that 
\begin{align}\label{AE40}
	&\int_{\mathcal C_{7/8}}
	(\mu^2+|\nabla v_\mu|^2)^{p/2}dxdt\notag\\
	&\leq\! 2^{p/2}\int_{\mathcal C_{7/8}}
	(1+|\nabla v_\mu|^p)dxdt\leq C(n,p)(1+M^2+M^p).
\end{align}

\noindent\noindent{\bf Step 2.}\ Let $1/2\le r<R\le7/8$, $m\ge2$ and $k=m+p-2$.\ Assuming that $G_\mu^m+G_\mu^k\in L^1(\mathcal C_R)$, we next prove that for $p>1,$
	\begin{align}\label{fin:power}
		&\operatorname*{ess\,sup}_{-r<t<0}\int_{B_r}G_\mu^m dx
		+\int_{\mathcal C_r}\big|\nabla G_\mu^{k/2}\big|^2dxdt \notag\\
		&\leq\! C(p,m)
		\bigg(\frac{\int_{\mathcal C_R}G_\mu^mdxdt}{R-r}
		+\frac{\int_{\mathcal C_R}G_\mu^kdxdt}{(R-r)^2}\bigg),\quad G_\mu=(\mu^2+|\nabla v_\mu|^2)^{1/2}.
	\end{align}
The result in \eqref{fin:power} can be obtained by using Lemma 3.2 in \cite{BDGLS2026}.\ Here we provide an alternative proof based on a scalar equation for $W:=G_\mu^2/2$, derived in \eqref{AE32} below.\ We proceed formally.\ For any fixed $\mu>0$, the following calculations are justified by spatial difference quotients and a standard approximation argument. For $P=\nabla v_\mu$ and $G_\mu=(\mu^2+|P|^2)^{1/2}$, denote
\begin{align*}
\mathbb B=G_\mu^{p-2}\left(I_n+(p-2)\frac{P^{\mathsf T}P}{G_\mu^2}\right),\quad \mathfrak{G}=\sum_{i=1}^{n} \nabla A_{p}^{(\mu)}(P)[\partial_{x_i}P]:\partial_{x_i}P,
\end{align*}
where $I_n$ is the $n\times n$ identity matrix and $\nabla A_{p}^{(\mu)}(P)[\partial_{x_i}P]$ denotes the derivative of $A_{p}^{(\mu)}$ at $P$ in the matrix direction $\partial_{x_i}P$, namely,
\begin{align*}
	\nabla A_{p}^{(\mu)}(P)[\partial_{x_i}P]
	=&\left.\frac{d}{dh}\right|_{h=0}
	\left(\big(\mu^2+|P+h\partial_{x_i}P|^2\big)^{(p-2)/2}(P+h\partial_{x_i}P)\right)\notag\\
	=&\,G_\mu^{p-2}\partial_{x_i}P+(p-2)G_\mu^{p-4}(P:\partial_{x_i}P)P.
\end{align*}
Differentiating the equation for $v_\mu$ with respect to $x_i$, we have
\begin{align*}
\partial_t P_i=\Div\big(\nabla A_{p}^{(\mu)}(P)[\partial_{x_i}P]\big),\quad 1\leq i\leq n.
\end{align*}
Then taking the scalar product with $P_i$, and summing over $i$, we deduce
\begin{align}\label{AE32}
	\partial_t W
	=&\sum_{i=1}^n P_i\cdot\partial_t P_i=\sum_{i,j=1}^n P_i\cdot\partial_{x_j}\partial_{x_i}(G_\mu^{p-2}P_j)\notag\\
	=&\sum_{j=1}^n\partial_{x_j}
	\bigg(\sum_{i=1}^n P_i\cdot
	\partial_{x_i}(G_\mu^{p-2}P_j)\bigg)
	-\sum_{i,j=1}^n\partial_{x_j}P_i\cdot
	\partial_{x_i}(G_\mu^{p-2}P_j)\notag\\
	=&\Div(\mathbb B\nabla W)-\mathfrak{G},
\end{align}
where we used the fact that
\begin{align*}
	\sum_{i=1}^n P_i\cdot\partial_{x_i}(G_\mu^{p-2}P_j)
	=&G_\mu^{p-2}\sum_{i=1}^n P_i\cdot\partial_{x_j}P_i
	+(p-2)G_\mu^{p-4}\sum_{i=1}^n
	(P_j\cdot P_i)\,\partial_{x_i}W\\
	=&G_\mu^{p-2}\partial_{x_j}W
	+(p-2)G_\mu^{p-4}(P^{\mathsf T}P\nabla W)_j
	=(\mathbb B\nabla W)_j,
\end{align*}
and
\begin{align*}
\sum_{j=1}^n\partial_{x_j}P_i\cdot\partial_{x_i}(G_\mu^{p-2}P_j)=\nabla A_p^{(\mu)}(P)[\partial_{x_i}P]:\partial_{x_i}P.
\end{align*}

Set $\lambda_p=\min\{1,p-1\}$ and $\Lambda_p=\max\{1,p-1\}$.
Observe that for $0\le b\le a$,
\begin{align}\label{AE35}
\lambda_p a\le a+(p-2)b\le\Lambda_p a.
\end{align}
For every $\xi\in\mathbb R^n$, we have 
\begin{align*}
G_\mu^{2-p}(\mathbb B\xi)\cdot\xi
=|\xi|^2+(p-2)\frac{|P\xi|^2}{G_\mu^2},
\quad
0\le\frac{|P\xi|^2}{G_\mu^2}
\le\frac{|P|^2|\xi|^2}{G_\mu^2}\le|\xi|^2.
\end{align*}
It then follows from \eqref{AE35} that
\begin{align}\label{AE37}
\lambda_pG_\mu^{p-2}I_n
\le\mathbb B\le\Lambda_pG_\mu^{p-2}I_n.
\end{align}
Since $\partial_{x_i}W=P:\partial_{x_i}P$, we have from the Cauchy--Schwarz inequality that
\begin{align*}
|\nabla W|^2
=\sum_{i=1}^n|P:\partial_{x_i}P|^2
\leq |P|^2\sum_{i=1}^n|\partial_{x_i}P|^2
\leq G_\mu^2|\nabla P|^2.
\end{align*}
Applying \eqref{AE35} with $a=|\nabla P|^2$ and $b=|\nabla W|^2/G_\mu^2$, we obtain
\begin{align}\label{AE36}
\mathfrak G
=G_\mu^{p-2}\left(
|\nabla P|^2+(p-2)\frac{|\nabla W|^2}{G_\mu^2}\right)
\ge\lambda_pG_\mu^{p-2}|\nabla P|^2.
\end{align}
For $1/2\le r<R\le7/8$, let $\rho=(R+r)/2$. Take $\zeta\in C^\infty(\overline{\mathcal C_R})$ such that
\begin{align*}
0\le\zeta\le1,\quad
\operatorname{supp}\zeta\subset\overline{B_\rho}\times[-\rho,0],
\quad
\zeta\equiv1\quad\text{on }\mathcal C_r,
\end{align*}
and
\begin{align*}
|\partial_t\zeta|+|\nabla\zeta|\leq\frac{8}{R-r},\quad\text{in }\mathcal C_R.
\end{align*}
Testing the scalar identity in \eqref{AE32} by $G_\mu^{m-2}\zeta^2$, it follows that
\begin{align}\label{AE38}
	&\frac{d}{dt}\int_{B_R}\frac{G_\mu^m}{m}\zeta^2dx+\int_{B_R}\zeta^2G_\mu^{m-2}\mathfrak{G}dx\notag\\ 
	&\leq\!\frac{d}{dt}\int_{B_R}\frac{G_\mu^m}{m}\zeta^2dx
	+\int_{B_R}\zeta^2G_\mu^{m-2}\mathfrak{G}dx +(m-2)\int_{B_R}\zeta^2G_\mu^{m-4}
	(\mathbb B\nabla W)\cdot\nabla Wdx\notag\\
	&\leq\!2\int_{B_R}\frac{G_\mu^m}{m}\zeta\partial_t\zeta dx
	-2\int_{B_R}\zeta G_\mu^{m-2}
	(\mathbb B\nabla W)\cdot\nabla\zeta dx\notag\\
	&\leq\! \frac{16}{m(R-r)}\int_{B_{R}}G_\mu^m dx+\int_{B_{R}} 2\zeta G_\mu^{m-2}|(\mathbb B\nabla W)\cdot\nabla\zeta|dx.
\end{align}
Recalling $k=m+p-2$ and using $|\nabla W|\le G_\mu|\nabla P|$, we obtain from \eqref{AE37}--\eqref{AE36} and Young's inequality that
\begin{align*}
	&2\zeta G_\mu^{m-2}|(\mathbb B\nabla W)\cdot\nabla\zeta|
	\le 2\bigl(\zeta G_\mu^{(k-2)/2}|\nabla P|\bigr)
	\bigl(\Lambda_pG_\mu^{k/2}|\nabla\zeta|\bigr)\notag\\
	&\leq\! \frac{\lambda_p}{2}\zeta^2G_\mu^{k-2}|\nabla P|^2
	+\frac{2\Lambda_p^2}{\lambda_p}G_\mu^k|\nabla\zeta|^2\le \frac12\zeta^2G_\mu^{m-2}\mathfrak G
	+\frac{2\Lambda_p^2}{\lambda_p}G_\mu^k|\nabla\zeta|^2,
\end{align*}
and
\begin{align*}
	\bigl|\nabla G_\mu^{k/2}\bigr|^2=\tfrac{k^2}{4}G_\mu^{k-2}|\nabla G_\mu|^2\le\tfrac{k^2}{4}G_\mu^{k-2}|\nabla P|^2\le\tfrac{k^2}{4\lambda_p}G_\mu^{m-2}\mathfrak{G}.
\end{align*}
Substituting these two inequalities into \eqref{AE38} and integrating up to any $t\in(-r,0)$, we complete the proof of \eqref{fin:power} with a constant independent of $\mu$.	
	
\noindent\noindent{\bf Step 3.}\ When $p\ge2$, we prove that
\begin{align}\label{AE107}
	\operatorname*{ess\,sup}_{-1/2<t<0}
	\|\nabla v_\mu(\cdot,t)\|_{L^{2n}(B_{1/2})}\leq\! C(1+M^{p/2}),\quad C=C(n,p).
\end{align}
For $k\ge m\geq2$, it follows that $G_\mu^m\le 1+G_\mu^k$.\ For $1/2\le r<R\le7/8$ and $t\in(-r,0)$, we deduce from H\"older's inequality that
	\begin{align*}
	\int_{B_r}G_\mu^{k+2m/d}dx
	\le
	\left(\int_{B_r}G_\mu^m\,dx\right)^{2/d}
	\left(\int_{B_r}G_\mu^{kd/(d-2)}dx\right)^{(d-2)/d}.
	\end{align*}
By letting $d=n+2$, we see that the embedding $W^{1,2}\hookrightarrow L^{2d/(d-2)}$ holds also when $n=2$. Applying this embedding to $G_\mu^{k/2}$ and integrating in $t$, we have from \eqref{fin:power} that
	\begin{align}\label{fin:iterate}
		\int_{\mathcal C_r}G_\mu^{k+2m/d}dxdt
		\le& C
		\left(\operatorname*{ess\,sup}_{-r<t<0}\int_{B_r}G_\mu^mdx\right)^{2/d}
		\int_{\mathcal C_r}\bigl(G_\mu^k+|\nabla G_\mu^{k/2}|^2\bigr)dxdt
		\notag\\
		\le& C(n,p,m,R-r)\left(1+\int_{\mathcal C_R}G_\mu^kdxdt\right)^{1+2/d}.
	\end{align}
	Starting from $m_0=2$, define
	\begin{align*}
	m_{j+1}=(1+2/d)m_j,\quad k_j=p-2+m_j,\quad 0\le j\le j_*:=\left\lceil\frac{\log n}{\log(1+2/d)}\right\rceil,
	\end{align*}
where $\lceil s\rceil$ denotes the smallest integer greater than or equal to $s$. For $0\le j\le j_*$, let 
\begin{align*}
R_j=\frac{7}{8}-\frac{j}{4j_*},\quad I_j=1+\int_{\mathcal C_{R_j}}G_\mu^{k_j}dxdt.
\end{align*}
Since $k_0=p$ and $R_0=7/8$, the estimate in \eqref{AE40} gives
\begin{align*}
I_0\le C(n,p)(1+M^2+M^p).
\end{align*}
For $0\le j<j_*$, we have
\begin{align*}
k_j+\frac{2m_j}{d}=k_{j+1}.
\end{align*}
Hence \eqref{fin:iterate}, applied with $(R,r)=(R_j,R_{j+1})$, yields that
\begin{align*}
I_{j+1}\le CI_j^{1+2/d}.
\end{align*}
Iterating this inequality and using $m_j=2(1+2/d)^j$, we obtain
\begin{align*}
I_{j_*}
\le C I_0^{(1+2/d)^{j_*}}
\le C(1+M^2+M^p)^{m_{j_*}/2},
\end{align*}
where $C=C(n,p).$ Since $k_{j_*}=m_{j_*}+p-2\ge m_{j_*}$ and $R_{j_*}>1/2$, it follows from \eqref{fin:power} with $(R,r)=(R_{j_*},1/2)$ that
\begin{align*}
	\operatorname*{ess\,sup}_{-1/2<t<0}
	\int_{B_{1/2}}G_\mu^{m_{j_*}}dx
	\le& C\int_{\mathcal C_{R_{j_*}}}
	\bigl(G_\mu^{m_{j_*}}+G_\mu^{k_{j_*}}\bigr)dxdt\\
	\le& C I_{j_*}\le C(1+M^2+M^p)^{m_{j_*}/2}.
\end{align*}
By the choice of $j_*$, we have $m_{j_*}\ge 2n$. Thus we have from H\"older's inequality that for $p\geq2$,
\begin{align}\label{AE57}
	\operatorname*{ess\,sup}_{-1/2<t<0}
	\|\nabla v_\mu(\cdot,t)\|_{L^{2n}(B_{1/2})}
	\leq& |B_{1/2}|^{1/(2n)-1/m_{j_*}}
	\bigg(
	\operatorname*{ess\,sup}_{-1/2<t<0}
	\int_{B_{1/2}}G_\mu^{m_{j_*}}\,dx
	\bigg)^{1/m_{j_*}}\notag\\
	\leq& C(1+M^2+M^p)^{1/2}
	\leq\! C(1+M^{p/2}).
\end{align}
	
\noindent\noindent{\bf Step 4.}\ This step is to prove that for $1<p<2$,
\begin{align}\label{AE100}
	\operatorname*{ess\,sup}_{-1/2<t<0}
	\|\nabla v_\mu(\cdot,t)\|_{L^{2n}(B_{1/2})}\leq\! C(1+M^{2/p}),\quad C=C(n,p).
\end{align}
To this end, we proceed in several substeps.

\emph{\textbf{Substep\,4.1.}}\ Pick $\rho\in C_{0}^\infty(B_1\times(0,1))$ such that
\begin{align*}
\rho\ge0,\quad
\int_{B_1\times(0,1)}\rho(y,\tau)dyd\tau=1.
\end{align*}
For $0<\varepsilon<1/16$, set
\begin{align*}
\rho_\varepsilon(z,s)
=\frac{1}{\varepsilon^{n+1}}
\rho\!\left(\frac{z}{\varepsilon},\frac{s}{\varepsilon}\right),\quad \text{for }(z,s)\in B_\varepsilon\times(0,\varepsilon).
\end{align*}
For $(x,t)\in\mathcal C_{15/16}$, define
\begin{align*}
	v_{\mu,\varepsilon}(x,t)
	=&\int_{B_\varepsilon\times(0,\varepsilon)}
	\rho_\varepsilon(z,s)v_\mu(x-z,t-s)dzds\\
	=&\int_{B_1\times(0,1)}
	\rho(y,\tau)v_\mu(x-\varepsilon y,t-\varepsilon\tau)dyd\tau,\\
	F_{\mu,\varepsilon}(x,t)
	=&\int_{B_1\times(0,1)}
	\rho(y,\tau)\,
	A_p^{(\mu)}\!\left(
	\nabla v_\mu(x-\varepsilon y,t-\varepsilon\tau)
	\right)dyd\tau .
\end{align*}
Convolving the equation for $v_\mu$ with $\rho_\varepsilon$, we have
\begin{align*}
\partial_t v_{\mu,\varepsilon}
=\operatorname{div}F_{\mu,\varepsilon},
\quad\text{in }B_{15/16}\times(-15/16,0).
\end{align*}
Moreover, when $\varepsilon\rightarrow0$, we obtain
\begin{align}\label{AE95}
	\nabla v_{\mu,\varepsilon}
	\longrightarrow \nabla v_\mu\quad
	\text{in }L^p(\mathcal C_{15/16}),\quad F_{\mu,\varepsilon}-A_p^{(\mu)}(\nabla v_{\mu})
	\longrightarrow 0\quad\text{in }L^{p'}(\mathcal C_{15/16}),
\end{align}
where $p'=p/(p-1).$ For $j\ge1$, define
\begin{align*}
\varepsilon_j=2^{-(j+4)}<1/16,\quad \nu_j=\varepsilon_j^3.
\end{align*}
Since
$|v_\mu|\le M$, differentiating the mollification kernel in space, we have
\begin{align*}
\|\nabla v_{\mu,\varepsilon_j}\|_{L^\infty(\mathcal C_{15/16})}
\leq\! M\|\nabla\rho_{\varepsilon_j}\|_{L^1(\mathbb R^{n+1})}
\leq\!\frac{M}{\varepsilon_j}
\|\nabla\rho\|_{L^1(\mathbb R^{n+1})},
\end{align*}
which shows that
\begin{align}\label{AE93}
\nu_j\int_{\mathcal C_{15/16}}
|\nabla v_{\mu,\varepsilon_j}|^2dxdt
\leq\! |\mathcal C_{15/16}|M^2
\|\nabla\rho\|_{L^1(\mathbb R^{n+1})}^2
\varepsilon_j
\longrightarrow0,
\end{align}
as $j\rightarrow\infty$. Let $w_j$ solve
\begin{align}\label{AE45}
\begin{cases}
	\partial_t w_j-\operatorname{div}\!\big(
	\big((\mu^2+|\nabla w_j|^2)^{\frac{p-2}{2}}+\nu_j\big)
	\nabla w_j\big)=0,
	& \text{in }B_{\frac{15}{16}}\times(-\frac{15}{16},0),\\[1pt]
	w_j=v_{\mu,\varepsilon_j},
	& \text{on }\partial B_{\frac{15}{16}}\times(-\frac{15}{16},0),\\[1pt]
	w_j(\cdot,-\frac{15}{16})=v_{\mu,\varepsilon_j}(\cdot,-\frac{15}{16}),
	& \text{in }B_{\frac{15}{16}}.
\end{cases}
\end{align}
For $z\in\mathbb{R}^{N}$, take
\begin{align*}
\Psi(z)=\frac12(|z|-M)_+^2,\quad
\nabla\Psi(z)=
\begin{cases}
	\displaystyle\left(1-\frac{M}{|z|}\right)z, & |z|>M,\\[2pt]
	0, & |z|\le M .
\end{cases}
\end{align*}
Since $w_j=v_{\mu,\varepsilon_j}$ on the parabolic boundary and $|v_{\mu,\varepsilon_j}|\le M$, the function $\nabla\Psi(w_j)$ has zero lateral trace and $\Psi(w_j(\cdot,-15/16))=0$.\ Testing the equation in \eqref{AE45} with $\nabla\Psi(w_j)$ and using the Steklov averaging, we obtain that for $\tau\in(-15/16,0),$
\begin{align*}
	&\int_{B_{15/16}}\Psi(w_j(x,\tau))dx\\
	&=-\int_{B_{15/16}\times(-15/16,\tau)}
	\Big(\big(\mu^2+|\nabla w_j|^2\big)^{\frac{p-2}{2}}+\nu_j\Big)
	\nabla w_j:\nabla\bigl(\nabla\Psi(w_j)\bigr)dxdt.
\end{align*}
On $\{|w_j|>M\}$, using the identity $w_j\cdot\partial_{x_i}w_j=|w_j|\partial_{x_i}|w_j|$, we derive
\begin{align*}
\nabla w_j:\nabla\bigl(\nabla\Psi(w_j)\bigr)
=\bigg(1-\frac{M}{|w_j|}\bigg)|\nabla w_j|^2+\frac{M}{|w_j|}\bigl|\nabla |w_j|\bigr|^2\geq0.
\end{align*}
On $\{|w_j|\le M\}$, the same integrand vanishes almost everywhere. Then we have
\begin{align*}
\int_{B_{15/16}}\big(|w_j(x,\tau)|-M\big)_+^2dx=0,
\quad\text{for a.e. }\tau\in(-15/16,0),
\end{align*}
which implies that
\begin{align}\label{AE80}
\|w_j\|_{L^\infty(\mathcal C_{15/16})}\le M.
\end{align}

\emph{\textbf{Substep\,4.2.}}\ For any given $j\geq0$, denote
\begin{align*}
c_j=(\mu^2+|\nabla w_j|^2)^{\frac{p-2}{2}}+\nu_j.
\end{align*}
Observe that $w_j-v_{\mu,\varepsilon_j}$ satisfies
\begin{align}\label{AE91}
\partial_t(w_j-v_{\mu,\varepsilon_j})=\operatorname{div}\bigl(c_j\nabla w_j-F_{\mu,\varepsilon_j}\bigr).
\end{align}
Then testing this equation with $w_j-v_{\mu,\varepsilon_j}$, we have from the Steklov averaging that
\begin{align}\label{AE46}
&\frac12\|w_j(\cdot,0)-v_{\mu,\varepsilon_j}(\cdot,0)\|_{L^2(B_{15/16})}^2\notag\\
&=-\int_{\mathcal C_{15/16}}
	(c_j\nabla w_j-F_{\mu,\varepsilon_j}):(\nabla w_j-\nabla v_{\mu,\varepsilon_j})dxdt.
\end{align}
For $c>0$ and $P,Q,F\in\mathbb R^{N\times n}$, it follows from Young's inequality that
\begin{align*}
	&(cP-F):(P-Q)=c|P|^2-(cQ+F):P+F:Q\\
	&\ge \frac c2|P|^2-\frac1{2c}|cQ+F|^2+F:Q\geq\frac c2|P|^2-\frac c2|Q|^2-\frac1{2c}|F|^2 .
\end{align*}
Applying this inequality to \eqref{AE46}, we obtain
\begin{align*}
	&\nu_j\int_{\mathcal C_{15/16}}|\nabla w_j|^2dxdt
	\le \int_{\mathcal C_{15/16}}
	\left(c_j|\nabla v_{\mu,\varepsilon_j}|^2
	+c_j^{-1}|F_{\mu,\varepsilon_j}|^2\right)dxdt\\
	&\leq\! (\mu^{p-2}+\nu_j)
	\int_{\mathcal C_{15/16}}|\nabla v_{\mu,\varepsilon_j}|^2dxdt
	+\frac1{\nu_j}
	\int_{\mathcal C_{15/16}}|F_{\mu,\varepsilon_j}|^2dxdt
	<\infty,
\end{align*}
where we also used the fact that $\nu_j\le c_j\le\mu^{p-2}+\nu_j$ for $1<p<2$.\ Therefore, $\nabla w_j\in L^2(\mathcal C_{15/16})$ for each fixed $j$. For  $j\geq0$, $0<\mu\leq1$ and $P\in\mathbb R^{N\times n}$, define
\begin{align*}
A_{\mu,j}(P)=A_p^{(\mu)}(P)+\nu_j P=\Big(\big(\mu^2+|P|^2\big)^{\frac{p-2}{2}}+\nu_j\Big)P.
\end{align*}
For $P\in\mathbb R^{N\times n}\setminus\{0\}$, define
\begin{align*}
\operatorname{span}\{P\}=\{\lambda P|\,\lambda\in\mathbb R\},
\quad
P^\perp=\{Q\in\mathbb R^{N\times n}|\,P:Q=0\}.
\end{align*}
Fix $P,Q\in\mathbb R^{N\times n}$ and $P\ne0$. If $Q\in P^\perp$, then we have
\begin{align*}
\nabla A_{\mu,j}(P)[Q]=\Big(\nu_j+(\mu^2+|P|^2)^{\frac{p-2}{2}}\Big)Q=:\lambda_\perp Q .
\end{align*}
To determine the eigenvalue on $\operatorname{span}\{P\}$, by taking $Q=P$, we obtain
\begin{align*}
	\nabla A_{\mu,j}(P)[P]=&\Big(\nu_j+(\mu^2+|P|^2)^{\frac{p-2}{2}}
	+(p-2)(\mu^2+|P|^2)^{\frac{p-4}{2}}|P|^2\Big)P\\
	=&\bigg(\nu_j+(\mu^2+|P|^2)^{\frac{p-2}{2}}\frac{\mu^2+(p-1)|P|^2}{\mu^2+|P|^2}\bigg)P=:\lambda_\parallel P.
\end{align*}
Since $\mathbb R^{N\times n}=P^\perp\oplus\operatorname{span}\{P\}$, these are all the eigenvalues of $\nabla A_{\mu,j}(P)$. For $P\ne0$, since $1<p<2$, we have
\begin{align*}
p-1
\le p-1+\frac{(2-p)\mu^2}{\mu^2+|P|^2}
=\frac{\mu^2+(p-1)|P|^2}{\mu^2+|P|^2}
=1-\frac{(2-p)|P|^2}{\mu^2+|P|^2}
\le1,
\end{align*}
which implies that
\begin{align*}
\nu_j\le\lambda_\parallel\le\lambda_\perp
\le\nu_j+\mu^{p-2}.
\end{align*}
At $P=0$, for every $Q\in\mathbb R^{N\times n}$, we have
\begin{align*}
\nabla A_{\mu,j}(0)[Q]
=&\lim_{t\to0}\frac{A_{\mu,j}(tQ)-A_{\mu,j}(0)}{t}=\lim_{t\to0}
\Big(\nu_j+(\mu^2+t^2|Q|^2)^{\frac{p-2}{2}}\Big)Q\notag\\
=&(\nu_j+\mu^{p-2})Q.
\end{align*}
For $P\ne0$, write
\begin{align*}
Q_\parallel=\frac{P:Q}{|P|^2}P,\quad Q_\perp=Q-Q_\parallel.
\end{align*}
It then follows from the preceding eigenvalue bounds that
\begin{align}\label{AE49}
\begin{cases}	
	\nabla A_{\mu,j}(P)[Q]:Q
	=\lambda_\perp|Q_\perp|^2+\lambda_\parallel|Q_\parallel|^2
	\ge \nu_j|Q|^2,\\
	|\nabla A_{\mu,j}(P)[Q]|^2
	=\lambda_\perp^2|Q_\perp|^2+\lambda_\parallel^2|Q_\parallel|^2
	\le (\mu^{p-2}+\nu_j)^2|Q|^2.
\end{cases}	
\end{align}
Both bounds also hold at $P=0$, where $\nabla A_{\mu,j}(0)[Q]=(\mu^{p-2}+\nu_j)Q$. Let $0<r<R<15/16$. For a vector-valued function $f:\mathcal C_R\to\mathbb R^N$ and $i\in\{1,\ldots,n\}$, define its spatial difference
quotient in the $i$-th coordinate direction by
\begin{align*}
	D_{i}^{\tau}f(x,t)=\frac{f(x+\tau e_i,t)-f(x,t)}{\tau},\quad 0<|\tau|<\frac{R-r}{4}.
\end{align*}
Note that
\begin{align*}
	&D_{i}^{\tau}(A_{\mu,j}(\nabla w_j))(x,t)\notag\\
	&=\int_0^1 \nabla A_{\mu,j}\!\left(
	(1-\theta)\nabla w_j(x,t)
	+\theta\nabla w_j(x+\tau e_i,t)
	\right)[D_{i}^{\tau}\nabla w_j(x,t)]d\theta.
\end{align*}
It then follows from \eqref{AE49} that
\begin{align}\label{AE51}
\begin{cases}	
	D_i^\tau(A_{\mu,j}(\nabla w_j)):D_i^\tau\nabla w_j
	\ge \nu_j|D_i^\tau\nabla w_j|^2,\\
	|D_i^\tau(A_{\mu,j}(\nabla w_j))|
	\le (\mu^{p-2}+\nu_j)|D_i^\tau\nabla w_j|.
\end{cases}	
\end{align}
For $0<r<R<15/16$, denote $\rho=(r+R)/2$. For $x\in B_\rho$ and $0\le\theta\le1$, we have
\begin{align*}
	|x+\theta\tau e_i|
	<\rho+\frac{R-r}{4}
	=\frac{r+3R}{4}<R.
\end{align*}
Thus all the spatial translations below remain in $B_R$. Observe that $D_{i}^{\tau}w_j$ solves
\begin{align}\label{AE50}
	\partial_t(D_{i}^{\tau}w_j)
	=\operatorname{div}\bigl(D_{i}^{\tau}
	(A_{\mu,j}(\nabla w_j))\bigr),
	\quad\text{in }\mathcal C_\rho.
\end{align}
Choose a smooth cutoff $0\le\zeta\le1$ such that $\zeta=1$ on $\mathcal C_r$, $\zeta$ vanishes near the lateral boundary and the bottom of $\mathcal C_\rho$, and $|\nabla\zeta|+|\partial_t\zeta|\leq C/(R-r)$. Testing the difference equation in \eqref{AE50} with $\zeta^2D_{i}^{\tau}w_j$ and utilizing Steklov averaging argument, we obtain that  for $-r<s<0,$
\begin{align}\label{AE52}
	&\frac12\int_{B_\rho}
	|\zeta D_{i}^{\tau}w_j(x,s)|^2dx+\int_{B_\rho\times(-\rho,s)}
	\zeta^2D_{i}^{\tau}(A_{\mu,j}(\nabla w_j)):
	D_{i}^{\tau}\nabla w_jdxdt\notag\\
	&=\int_{B_\rho\times(-\rho,s)}
	\zeta\partial_t\zeta|D_{i}^{\tau}w_j|^2dxdt\notag\\
	&\quad-2\int_{B_\rho\times(-\rho,s)}
	\zeta D_{i}^{\tau}(A_{\mu,j}(\nabla w_j)):(D_{i}^{\tau}w_j\otimes\nabla\zeta)dxdt.
\end{align}
Combining \eqref{AE51} and Young's inequality, it follows that
\begin{align*}
	&2\zeta|D_i^\tau(A_{\mu,j}(\nabla w_j))||D_i^\tau w_j||\nabla\zeta|\le
	2\bigl(\zeta|D_i^\tau\nabla w_j|\bigr)\bigl((\mu^{p-2}+\nu_j)|D_i^\tau w_j|\,|\nabla\zeta|\bigr)\\
	&\leq\!\frac{\nu_j}{2}\zeta^2|D_i^\tau\nabla w_j|^2+\frac{2(\mu^{p-2}+\nu_j)^2}{\nu_j}|\nabla\zeta|^2|D_i^\tau w_j|^2.
\end{align*}
Inserting this into \eqref{AE52}, we have from \eqref{AE51} again that
\begin{align*}
	\int_{\mathcal C_r}|D_{i}^{\tau}\nabla w_j|^2dxdt
	&\le C\bigg(\frac{1}{\nu_j(R-r)}+\frac{(\mu^{p-2}+\nu_j)^2}{\nu_j^2(R-r)^2}\bigg)
	\int_{\mathcal C_\rho}|D_{i}^{\tau}w_j|^2dxdt.
\end{align*}
Note that
\begin{align*}
D_{i}^{\tau}w_j(x,t)
=\int_0^1\partial_{x_i}w_j(x+\theta\tau e_i,t)d\theta,
\quad\text{for a.e. }(x,t)\in\mathcal C_\rho.
\end{align*}
By Jensen's inequality, we obtain
\begin{align*}
	\int_{\mathcal C_\rho}|D_{i}^{\tau}w_j|^2dxdt
	&\le \int_0^1\int_{\mathcal C_\rho}
	|\partial_{x_i}w_j(x+\theta\tau e_i,t)|^2dxdtd\theta\le \int_{\mathcal C_R}|\nabla w_j|^2dxdt.
\end{align*}
Since $\nabla w_j\in L^2(\mathcal C_{15/16})$, it then follows that
\begin{align*}
\sup_{0<|\tau|<(R-r)/4}
\int_{\mathcal C_r}|D_{i}^{\tau}\nabla w_j|^2\,dxdt
\le C(n,p,\mu,\nu_j,R-r)
\int_{\mathcal C_R}|\nabla w_j|^2\,dxdt<\infty,
\end{align*}
which implies that
\begin{align}\label{AE53}
\nabla^2w_j\in L^2(\mathcal C_r),\quad\text{for every }0<r<15/16.
\end{align}

\emph{\textbf{Substep\,4.3.}}\ For any fixed $j\geq0$ and $0<\mu\leq1$, denote 
\begin{align*}
H_{\mu,j}=(\mu^2+|\nabla w_j|^2)^{1/2}.
\end{align*}
Fix $\ell\ge2$, $L>0$ and $s\geq0$, define
\begin{align*}
\phi_L(s)=\min\{s,L\}^{\ell-2},\quad
\Phi_L(s)=\int_0^s \theta\phi_L(\theta)d\theta.
\end{align*}
Let $P=\nabla w_j$ and $P_i=\partial_{x_i}w_j$. From \eqref{AE45} and \eqref{AE53}, we have 
\begin{align}\label{AE54}
\partial_tP_i=\operatorname{div}\bigl(\partial_{x_i}A_{\mu,j}(P)\bigr),\quad\partial_{x_i}A_{\mu,j}(P)
=\nabla A_{\mu,j}(P)[\partial_{x_i}P].
\end{align}
Set
\begin{align}\label{AE73}
\mathbb B_{\mu,j}
=(H_{\mu,j}^{p-2}+\nu_j)I_n
+(p-2)H_{\mu,j}^{p-4}P^{\mathsf T}P.
\end{align}
Similar to \eqref{AE37}, we obtain that for $1<p<2$,
\begin{align}\label{AE56}
\bigl(\nu_j+(p-1)H_{\mu,j}^{p-2}\bigr)I_n\le\mathbb B_{\mu,j}\le(\nu_j+H_{\mu,j}^{p-2})I_n\le(\nu_j+\mu^{p-2})I_n.
\end{align}
Pick a smooth cutoff $0\le\zeta\le1$ equal to one on $\mathcal C_r$ and vanishing near the lateral boundary and the bottom of $\mathcal C_R$, with
$|\partial_t\zeta|+|\nabla\zeta|\le C/(R-r)$.\ Testing the differentiated equation in \eqref{AE54} with $\zeta^2\phi_L(H_{\mu,j})P_i$, we deduce from Steklov averaging argument that
\begin{align*}
	&\frac{d}{dt}\int_{B_R}\zeta^2\Phi_L(H_{\mu,j})dx+\int_{B_R}\zeta^2\phi_L(H_{\mu,j})
	\sum_{i=1}^n \nabla A_{\mu,j}(P)[\partial_{x_i}P]:\partial_{x_i}Pdx\\
	&\quad+\int_{B_R}\zeta^2\phi_L'(H_{\mu,j})H_{\mu,j}
	(\mathbb B_{\mu,j}\nabla H_{\mu,j})\cdot\nabla H_{\mu,j}dx\\
	&=2\int_{B_R}\zeta\,\partial_t\zeta\,\Phi_L(H_{\mu,j})dx-2\int_{B_R}\zeta\phi_L(H_{\mu,j})H_{\mu,j}(\mathbb B_{\mu,j}\nabla H_{\mu,j})\cdot\nabla\zeta dx.
\end{align*}
The last term on the left is nonnegative, since $\phi_L'\ge0$ and $\mathbb B_{\mu,j}$ is positive definite. For every $Q\in\mathbb R^{N\times n}$, we deduce from Cauchy--Schwarz inequality that
\begin{align*}
(P:Q)^2\le |P|^2|Q|^2\le H_{\mu,j}^2|Q|^2,
\end{align*}
which, together with the fact of $p-2<0$, shows that
\begin{align}\label{AE75}
	&\nabla A_{\mu,j}(P)[Q]:Q
	=(H_{\mu,j}^{p-2}+\nu_j)|Q|^2
	+(p-2)H_{\mu,j}^{p-4}(P:Q)^2\notag\\
	&\geq\! (H_{\mu,j}^{p-2}+\nu_j)|Q|^2+(p-2)H_{\mu,j}^{p-2}|Q|^2\geq\bigl(\nu_j+(p-1)H_{\mu,j}^{p-2}\bigr)|Q|^2.
\end{align}
Taking $Q=\partial_{x_i}P$, we obtain
\begin{align*}
\sum_{i=1}^n\nabla A_{\mu,j}(P)[\partial_{x_i}P]:\partial_{x_i}P\ge\nu_j\sum_{i=1}^n|\partial_{x_i}P|^2=\nu_j|\nabla^2w_j|^2.
\end{align*}
In view of $|\nabla H_{\mu,j}|\le|\nabla^2w_j|$, it follows from \eqref{AE56} and Young's inequality that
\begin{align*}
	&2\zeta\phi_L(H_{\mu,j})H_{\mu,j}
	\big|(\mathbb B_{\mu,j}\nabla H_{\mu,j})\cdot\nabla\zeta\big|\\
	&\leq\!
	2\Bigl(\zeta\sqrt{\phi_L(H_{\mu,j})}|\nabla ^2w_j|\Bigr)
	\Bigl((\nu_j+\mu^{p-2})\sqrt{\phi_L(H_{\mu,j})}H_{\mu,j}|\nabla\zeta|\Bigr)\\
	&\leq\!
	\frac{\nu_j}{2}\zeta^2\phi_L(H_{\mu,j})|\nabla ^2w_j|^2
	+\frac{2(\nu_j+\mu^{p-2})^2}{\nu_j}
	\phi_L(H_{\mu,j})H_{\mu,j}^2|\nabla\zeta|^2.
\end{align*}
Combining these above facts and integrating from $-R$ to $s\in(-r,0)$, we deduce
\begin{align*}
	&\int_{B_r}\Phi_L(H_{\mu,j}(x,s))dx
	+\frac{\nu_j}{2}\int_{B_r\times(-r,s)}
	\phi_L(H_{\mu,j})|\nabla ^2w_j|^2dxdt\leq\! C
	\int_{\mathcal C_R}H_{\mu,j}^{\ell}dxdt,
\end{align*}
where $C=C(j,\mu,\ell,r,R)$, and we also utilized the fact that
\begin{align*}
0\le\Phi_L(H_{\mu,j})\le\ell^{-1}H_{\mu,j}^{\ell},\quad\phi_L(H_{\mu,j})H_{\mu,j}^2\le H_{\mu,j}^{\ell}.
\end{align*}
By sending $L\rightarrow\infty$, we obtain
\begin{align*}
\frac1\ell\operatorname*{ess\,sup}_{-r<t<0}\int_{B_r}H_{\mu,j}^{\ell}dx+\frac{\nu_j}{2}\int_{\mathcal C_r} H_{\mu,j}^{\ell-2}|\nabla ^2w_j|^2dxdt
\le C\int_{\mathcal C_R}H_{\mu,j}^{\ell}dxdt,
\end{align*}
where $C=C(j,\mu,\ell,r,R).$ Note that
\begin{align*}
\big|\nabla H_{\mu,j}^{\ell/2}\big|^2
=\frac{\ell^2}{4}H_{\mu,j}^{\ell-2}|\nabla H_{\mu,j}|^2
\le\frac{\ell^2}{4}H_{\mu,j}^{\ell-2}|\nabla ^2w_j|^2 .
\end{align*}
Hence we obtain
\begin{align}\label{AE70}
\operatorname*{ess\,sup}_{-r<t<0}\int_{B_r}H_{\mu,j}^{\ell}dx+\int_{\mathcal C_r}\big|\nabla H_{\mu,j}^{\ell/2}\big|^2dxdt\le C(j,\mu,\ell,R-r)\int_{\mathcal C_R}H_{\mu,j}^{\ell}dxdt.
\end{align}
For $0<r<R<15/16$, we have from H\"older's inequality, \eqref{AE70} and the spatial embedding $W^{1,2}(B_r)\hookrightarrow L^{2(n+2)/n}(B_r)$ that
\begin{align}\label{AE60}
	&\int_{\mathcal C_r}
	H_{\mu,j}^{\ell(1+2/(n+2))}dxdt\le
	\left(\operatorname*{ess\,sup}_{-r<t<0}
	\int_{B_r}H_{\mu,j}^{\ell}dx\right)^{\frac{2}{n+2}}
	\int_{-r}^{0}
	\|H_{\mu,j}^{\ell/2}(\cdot,t)\|_{L^{2(n+2)/n}(B_r)}^2dt\notag\\
	&\leq\! C(n,r)
	\left(\operatorname*{ess\,sup}_{-r<t<0}
	\int_{B_r}H_{\mu,j}^{\ell}dx\right)^{\frac{2}{n+2}}
	\int_{\mathcal C_r}\left(H_{\mu,j}^{\ell}+|\nabla H_{\mu,j}^{\ell/2}|^2\right)dxdt\notag\\
	&\leq\! C(j,\mu,\ell,r,R)
	\left(\int_{\mathcal C_R}H_{\mu,j}^{\ell}dxdt
	\right)^{1+\frac{2}{n+2}}.
\end{align}
Starting from \eqref{AE60} with $\ell=2$ and after finitely many steps on nested cylinders, we have from the same argument as in \eqref{AE57} that
\begin{align}\label{AE72}
H_{\mu,j}\in L^{2n}(\mathcal C_{7/8}).
\end{align}

\emph{\textbf{Substep\,4.4.}}\ Choose $\eta\in C^\infty(\overline{\mathcal C_{7/8}})$ such that $0\le\eta\le1,$ $\eta\equiv1$ on $\mathcal C_{3/4}$, $\eta\equiv0$ on $\mathcal C_{7/8}\setminus\mathcal C_{13/16}$. For $j\geq0$, set
\begin{align}\label{AE98}
K_j=\int_{\mathcal C_{7/8}}\eta^{4n}|\nabla w_j|^{2n}dxdt,
\quad
E_j=\int_{\mathcal C_{7/8}}|\nabla w_j|^pdxdt.
\end{align}
Since $|\nabla w_j|\le H_{\mu,j}$, it follows from \eqref{AE72} that
\begin{align*}
\int_{\mathcal C_{3/4}}|\nabla w_j|^{2n}dxdt\le K_j \le\int_{\mathcal C_{7/8}}H_{\mu,j}^{2n}dxdt
<\infty.
\end{align*}
Since $n\ge2$ and $1<p<2$, we have $2n-p>2$. For $L>0$ and $s\geq0$, define
\begin{align*}
\psi_L(s)=\min\{s,L\}^{2n-p-2},\quad
\Psi_L(s)=\int_0^s \theta\psi_L(\theta)d\theta .
\end{align*}
Testing the $i$-th differentiated equation in \eqref{AE54} with $\eta^{4n}\psi_L(|\nabla w_j|)\partial_{x_i}w_j$, we obtain from the Steklov averaging that for $s\in(-7/8,0)$,
\begin{align*}
	&\int_{B_{7/8}}\eta(x,s)^{4n}
	\Psi_L(|\nabla w_j(x,s)|)dx\\
	&\quad+
	\int_{B_{7/8}\times(-7/8,s)}
	\eta^{4n}\psi_L(|\nabla w_j|)
	\sum_{i=1}^n
	\nabla  A_{\mu,j}(\nabla w_j)[\partial_{x_i}\nabla w_j]:
	\partial_{x_i}\nabla w_jdxdt\\
	&\quad+
	\int_{B_{7/8}\times(-7/8,s)}
	\eta^{4n}\psi_L'(|\nabla w_j|)|\nabla w_j|\,
	\bigl(\mathbb B_{\mu,j}\nabla|\nabla w_j|\bigr)
	\cdot\nabla|\nabla w_j|dxdt\\
	&=4n\int_{B_{7/8}\times(-7/8,s)}
	\eta^{4n-1}\partial_t\eta
	\Psi_L(|\nabla w_j|)dxdt\\
	&\quad-
	4n\int_{B_{7/8}\times(-7/8,s)}
	\eta^{4n-1}\psi_L(|\nabla w_j|)|\nabla w_j|
	\bigl(\mathbb B_{\mu,j}\nabla|\nabla w_j|\bigr)
	\cdot\nabla\eta dxdt,
\end{align*}
where $\mathbb B_{\mu,j}$ is defined by \eqref{AE73}. From \eqref{AE75}, we have
\begin{align*}
\sum_{i=1}^n
\nabla A_{\mu,j}(\nabla w_j)[\partial_{x_i}\nabla w_j]:
\partial_{x_i}\nabla w_j
\ge (p-1)(H_{\mu,j}^{p-2}+\nu_j)|\nabla ^2w_j|^2 .
\end{align*}
Observe that
\begin{align*}
s\psi_L'(s)
=(2n-p-2)s^{2n-p-2}\mathbf 1_{\{0<s<L\}}\geq0,
\quad s>0,\; s\neq L,
\end{align*}
where $\mathbf{1}_{\{0<s<L\}}$ denotes the indicator function of the set $\{0<s<L\}$.\ At $s=0$, we set $s\psi_L'(s)=0$. This, in combination with \eqref{AE56}, shows that
\begin{align*}
\eta^{4n}\psi_L'(|\nabla w_j|)|\nabla w_j|\bigl(\mathbb B_{\mu,j}\nabla|\nabla w_j|\bigr)\cdot\nabla|\nabla w_j|\ge0.
\end{align*}
For the spatial cutoff term, in light of $|\nabla|\nabla w_j||\le|\nabla ^2w_j|$, we deduce from \eqref{AE56} and Young's inequality that
\begin{align*}
	&4n\eta^{4n-1}\psi_L(|\nabla w_j|)|\nabla w_j|\,|\bigl(\mathbb B_{\mu,j}\nabla|\nabla w_j|\bigr)
	\cdot\nabla\eta|\\
	&\leq\!
	\frac{p-1}{2}\eta^{4n}\psi_L(|\nabla w_j|)
	(H_{\mu,j}^{p-2}+\nu_j)|\nabla ^2w_j|^2\\
	&\quad
	+C(n,p)\eta^{4n-2}|\nabla\eta|^2
	(H_{\mu,j}^{p-2}+\nu_j)\psi_L(|\nabla w_j|)|\nabla w_j|^2 .
\end{align*}
Substituting the preceding estimates into the energy identity, we obtain 
\begin{align}\label{AE79}
	&\int_{\mathcal C_{7/8}}
	\eta^{4n}\psi_L(|\nabla w_j|)H_{\mu,j}^{p-2}|\nabla^2 w_j|^2dxdt\notag\\
	&\leq\! \frac{8n}{p-1}\int_{\mathcal C_{7/8}}
	\eta^{4n-1}|\partial_t\eta|
	\Psi_L(|\nabla w_j|)dxdt\notag\\
	&\quad+C(n,p)\int_{\mathcal C_{7/8}}
	\eta^{4n-2}|\nabla\eta|^2
	(H_{\mu,j}^{p-2}+\nu_j)
	\psi_L(|\nabla w_j|)|\nabla w_j|^2dxdt.
\end{align}
Observe that
\begin{align*}
\Psi_L(s)\longrightarrow\frac{s^{2n-p}}{2n-p},
\quad
\psi_L(s)s^2\longrightarrow s^{2n-p},
\quad\text{as }L\to\infty.
\end{align*}
Then sending $L\rightarrow\infty$ in \eqref{AE79}, we deduce
\begin{align}\label{AE85}
	\mathcal H
	:=&\int_{\mathcal C_{7/8}}
	\eta^{4n}H_{\mu,j}^{p-2}
	|\nabla w_j|^{2n-p-2}|\nabla ^2w_j|^2dxdt\notag\\
	\le& C\int_{\mathcal C_{7/8}}
	\big(
	\eta^{4n-1}|\partial_t\eta|\,|\nabla w_j|^{2n-p}
	+\eta^{4n-2}|\nabla\eta|^2
	(H_{\mu,j}^{p-2}+\nu_j)|\nabla w_j|^{2n-p}
	\big)dxdt\notag\\
	\le& C(n,p)\int_{\mathcal C_{7/8}}
	\eta^{4n-2}
	\bigl(|\nabla w_j|^{2n-p}+|\nabla w_j|^{2n-2}\bigr)dxdt,
\end{align}
where we also made use of the fact that for $1<p<2$,
\begin{align*}
H_{\mu,j}^{p-2}|\nabla w_j|^{2n-p}\le |\nabla w_j|^{2n-2},
\quad\text{on }\{|\nabla w_j|>0\}.
\end{align*}
Using \eqref{AE80}, it follows from integration by parts that
\begin{align}\label{AE81}
	K_j
	=&-\int_{\mathcal C_{7/8}}w_j\cdot\operatorname{div}
	\bigl(\eta^{4n}|\nabla w_j|^{2n-2}\nabla w_j\bigr)dxdt\notag\\
	\le& CM\int_{\mathcal C_{7/8}}
	\eta^{4n-1}|\nabla w_j|^{2n-1}dxdt
	+CM\int_{\mathcal C_{7/8}}
	\eta^{4n}|\nabla w_j|^{2n-2}|\nabla ^2w_j|dxdt.
\end{align}
From H\"{o}lder's inequality, we obtain
\begin{align}\label{AE82}
	&\int_{\mathcal C_{7/8}}
	\eta^{4n}|\nabla w_j|^{2n-2}|\nabla ^2w_j|dxdt\notag\\
	&\leq\! \mathcal H^{1/2}\bigg(\int_{\mathcal C_{7/8}}\eta^{4n}H_{\mu,j}^{2-p}|\nabla w_j|^{2n+p-2}dxdt\bigg)^{1/2}\le C\mathcal H^{1/2}
	\bigl(K_j+\mu^{2n}\bigr)^{1/2},
\end{align}
where in the last inequality we also utilized the fact that for $1<p<2$,
\begin{align*}
H_{\mu,j}^{2-p}|\nabla w_j|^{2n+p-2}
\le 2^{(2-p)/2}
\begin{cases}
	|\nabla w_j|^{2n}, &\text{if } |\nabla w_j|\ge\mu,\\
	\mu^{2n},          &\text{if } |\nabla w_j|<\mu .
\end{cases}
\end{align*}
To justify the spatial integration by parts in \eqref{AE81}, we first replace $|\nabla w_j|^{2n-2}$ by $\mathscr{G}_L(|\nabla w_j|)$, where $\mathscr{G}_{L}(r)=\min\{r,L\}^{2n-2}$ for $r\geq0$. Note that $|\nabla|\nabla w_j||\le|\nabla^2 w_j|$ and
\begin{align*}
0\le\mathscr{G}_{L}(r)\le r^{2n-2},
\quad
0\le r\mathscr{G}_{L}'(r)\le(2n-2)r^{2n-2},
\quad\text{for a.e. }r>0.
\end{align*}
Then we derive
\begin{align*}
	&\left|\operatorname{div}
	\bigl(\eta^{4n}\mathscr{G}_{L}(|\nabla w_j|)\nabla w_j\bigr)\right|\\
	&\leq\! C(n)\eta^{4n-1}|\nabla\eta|\,|\nabla w_j|^{2n-1}
	+C(n)\eta^{4n}|\nabla w_j|^{2n-2}|\nabla^2w_j|.
\end{align*}
The first term is integrable because $\nabla w_j\in L^{2n}(\mathcal C_{7/8})$, and the second is integrable by \eqref{AE82}. Then the result in \eqref{AE81} is justified by letting $L\to\infty$.

A combination of \eqref{AE81}--\eqref{AE82} gives that
\begin{align}\label{AE86}
	K_j
	&\leq\! CM\int_{\mathcal C_{7/8}}
	\eta^{4n-1}|\nabla w_j|^{2n-1}dxdt
	+CM\mathcal H^{1/2}
	\bigl(K_j+\mu^{2n}\bigr)^{1/2}.
\end{align}
By Young's inequality, we have
\begin{align*}
CM\mathcal H^{1/2}\bigl(K_j+\mu^{2n}|\mathcal C_{7/8}|\bigr)^{1/2}
\leq \frac12 K_j+\frac12\mu^{2n}+CM^2\mathcal H.
\end{align*}
Substituting this and \eqref{AE85} into \eqref{AE86}, we obtain 
\begin{align}\label{AE90}
	K_j&\leq\! \mu^{2n}+CM\int_{\mathcal C_{7/8}}\eta^{4n-1}|\nabla w_j|^{2n-1}dxdt \notag\\
	&\quad+CM^2\int_{\mathcal C_{7/8}}\eta^{4n-2}\bigl(|\nabla w_j|^{2n-p}+|\nabla w_j|^{2n-2}\bigr)dxdt,
\end{align}
where $C=C(n,p)$.\ We now estimate the three integrals in \eqref{AE90} by interpolation between $K_j$ and $E_j$. For $p<\ell<2n$, set
\begin{align*}
\theta=\frac{\ell-p}{2n-p},
\quad
1-\theta=\frac{2n-\ell}{2n-p}.
\end{align*}
Then we have $0<\theta<1$ and $2n\theta+p(1-\theta)=\ell$. If $0<m\leq\frac{4n(2n-\ell)}{2n-p}$, then we have
\begin{align*}
4n-m\ge4n\theta,
\quad
\eta^{4n-m}\le\eta^{4n\theta}.
\end{align*}
Hence, for $0<m\leq\frac{4n(2n-\ell)}{2n-p}$, it follows from H\"older's inequality that
\begin{align*}
	\int_{\mathcal C_{7/8}}
	\eta^{4n-m}|\nabla w_j|^\ell dxdt
	&\leq \int_{\mathcal C_{7/8}}
	\bigl(\eta^{4n}|\nabla w_j|^{2n}\bigr)^\theta
	\bigl(|\nabla w_j|^p\bigr)^{1-\theta}dxdt\leq K_j^{\frac{\ell-p}{2n-p}}E_j^{\frac{2n-\ell}{2n-p}}.
\end{align*}
The condition of $0<m\leq\frac{4n(2n-\ell)}{2n-p}$ holds for each of the following three pairs
\begin{align*}
(\ell,m)=(2n-1,1),\quad(2n-p,2),\quad(2n-2,2).
\end{align*}
From Young's inequality, we deduce that for every $\epsilon>0$,
\begin{align*}
	M\int_{\mathcal C_{7/8}}
	\eta^{4n-1}|\nabla w_j|^{2n-1}dxdt
	\leq&\epsilon K_j+C_\epsilon M^{2n-p}E_j,\\
	M^2\int_{\mathcal C_{7/8}}
	\eta^{4n-2}|\nabla w_j|^{2n-p}dxdt
	\leq&\epsilon K_j+C_\epsilon M^{2(2n-p)/p}E_j,\\
	M^2\int_{\mathcal C_{7/8}}
	\eta^{4n-2}|\nabla w_j|^{2n-2}dxdt
	\leq&\epsilon K_j+C_\epsilon M^{2n-p}E_j .
\end{align*}
Substituting these inequalities into \eqref{AE90} and taking $\epsilon$ sufficiently small, we obtain
\begin{align}\label{AE97}
K_j\leq\! 2\mu^{2n}
+C(n,p)\bigl(M^{2n-p}+M^{2(2n-p)/p}\bigr)E_j,
\end{align}
where $K_{j}$ and $E_{j}$ are defined in \eqref{AE98}.

\emph{\textbf{Substep\,4.5.}}\ Testing \eqref{AE91} with $w_j-v_{\mu,\varepsilon_j}$ and utilizing Steklov averaging argument, it follows that 
\begin{align}\label{AE92}
	&\frac12
	\|(w_j-v_{\mu,\varepsilon_j})(\cdot,0)\|_{L^2(B_{15/16})}^2
	+\int_{\mathcal C_{15/16}}
	\bigl(A_p^{(\mu)}(\nabla w_j):\nabla w_j
	+\nu_j|\nabla w_j|^2\bigr)dxdt\notag\\
	&=\int_{\mathcal C_{15/16}}
	A_p^{(\mu)}(\nabla w_j):\nabla v_{\mu,\varepsilon_j}dxdt
	+\nu_j\int_{\mathcal C_{15/16}}
	\nabla w_j:\nabla v_{\mu,\varepsilon_j}dxdt\notag\\
	&\quad
	+\int_{\mathcal C_{15/16}}
	F_{\mu,\varepsilon_j}:
	(\nabla w_j-\nabla v_{\mu,\varepsilon_j})dxdt.
\end{align}
For $1<p<2$ and $P\in\mathbb{R}^{N\times n}$, we deduce that $|A_p^{(\mu)}(P)|\le |P|^{p-1},$ and
\begin{align*}
A_p^{(\mu)}(P):P
=(\mu^2+|P|^2)^{p/2}
-\mu^2(\mu^2+|P|^2)^{(p-2)/2}
\ge |P|^p-\mu^p .
\end{align*}
It then follows from Young's inequality that
\begin{align*}
	A_p^{(\mu)}(\nabla w_j):\nabla v_{\mu,\varepsilon_j}
	&\leq\! \tfrac14|\nabla w_j|^p
	+C(p)|\nabla v_{\mu,\varepsilon_j}|^p,\\
	\nu_j\nabla w_j:\nabla v_{\mu,\varepsilon_j}
	&\leq\! \tfrac{\nu_j}{2}|\nabla w_j|^2
	+\tfrac{\nu_j}{2}|\nabla v_{\mu,\varepsilon_j}|^2,\\
	F_{\mu,\varepsilon_j}:
	(\nabla w_j-\nabla v_{\mu,\varepsilon_j})
	&\leq\! \tfrac14|\nabla w_j|^p
	+C(p)\bigl(|F_{\mu,\varepsilon_j}|^{p'}
	+|\nabla v_{\mu,\varepsilon_j}|^p\bigr).
\end{align*}
Substituting these inequalities into \eqref{AE92}, we have
\begin{align*}
	&\frac12\int_{\mathcal C_{15/16}}|\nabla w_j|^pdxdt
	+\frac{\nu_j}{2}\int_{\mathcal C_{15/16}}|\nabla w_j|^2dxdt\\
	&\leq\! \mu^p|\mathcal C_{15/16}|
	+C(p)\int_{\mathcal C_{15/16}}
	\bigl(|\nabla v_{\mu,\varepsilon_j}|^p
	+|F_{\mu,\varepsilon_j}|^{p'}\bigr)dxdt
	+\frac{\nu_j}{2}\int_{\mathcal C_{15/16}}
	|\nabla v_{\mu,\varepsilon_j}|^2dxdt.
\end{align*}
The first integral on the right is uniformly bounded in $j$, since $\nabla v_{\mu,\varepsilon_j}\to\nabla v_\mu$ in $L^p$ and $F_{\mu,\varepsilon_j}\to A_p^{(\mu)}(\nabla v_\mu)$ in $L^{p'}$ on $\mathcal C_{15/16}$. The last term tends to zero by using \eqref{AE93}. Consequently, we derive
\begin{align}\label{AE96}
\sup_j\int_{\mathcal C_{15/16}}|\nabla w_j|^pdxdt<\infty.
\end{align}

On the other hand, we rewrite \eqref{AE92} as follows:
\begin{align*}
	&\frac12
	\|(w_j-v_{\mu,\varepsilon_j})(\cdot,0)\|_{L^2(B_{15/16})}^2+\frac{\nu_j}{2}\int_{\mathcal C_{15/16}}
	\bigl(|\nabla w_j|^2+|\nabla w_j-\nabla v_{\mu,\varepsilon_j}|^2\bigr)dxdt\\
	&\quad+\int_{\mathcal C_{15/16}}\bigl(A_p^{(\mu)}(\nabla w_j)-A_p^{(\mu)}(\nabla v_{\mu,\varepsilon_j})\bigr):(\nabla w_j-\nabla v_{\mu,\varepsilon_j})dxdt\\
	&=\int_{\mathcal C_{15/16}}\bigl(F_{\mu,\varepsilon_j}-A_p^{(\mu)}(\nabla v_{\mu,\varepsilon_j})\bigr):
	(\nabla w_j-\nabla v_{\mu,\varepsilon_j})dxdt
	+\frac{\nu_j}{2}\int_{\mathcal C_{15/16}}
	|\nabla v_{\mu,\varepsilon_j}|^2dxdt,
\end{align*}
which, combined with the monotonicity of $A_p^{(\mu)}$, H\"older's inequality and \eqref{AE93}, leads to that
\begin{align*}
	0\leq& \int_{\mathcal C_{15/16}}
	\bigl(A_p^{(\mu)}(\nabla w_j)
	-A_p^{(\mu)}(\nabla v_{\mu,\varepsilon_j})\bigr):
	(\nabla w_j-\nabla v_{\mu,\varepsilon_j})dxdt\\
	\leq&
	\|F_{\mu,\varepsilon_j}
	-A_p^{(\mu)}(\nabla v_{\mu,\varepsilon_j})\|
	_{L^{p'}(\mathcal C_{15/16})}
	\|\nabla w_j-\nabla v_{\mu,\varepsilon_j}\|
	_{L^p(\mathcal C_{15/16})}\\
	&+\frac{\nu_j}{2}\int_{\mathcal C_{15/16}}
	|\nabla v_{\mu,\varepsilon_j}|^2dxdt.
\end{align*}
From Chapter 12 in \cite{L2019} and \eqref{AE95}, we have
\begin{align*}
	&\|F_{\mu,\varepsilon_j}
	-A_p^{(\mu)}(\nabla v_{\mu,\varepsilon_j})\|_{L^{p'}(\mathcal C_{15/16})}\\
	&\leq\!
	\|F_{\mu,\varepsilon_j}
	-A_p^{(\mu)}(\nabla v_\mu)\|_{L^{p'}(\mathcal C_{15/16})}
	+\|A_p^{(\mu)}(\nabla v_\mu)
	-A_p^{(\mu)}(\nabla v_{\mu,\varepsilon_j})\|_{L^{p'}(\mathcal C_{15/16})}\notag\\
	&\leq\!
	\|F_{\mu,\varepsilon_j}
	-A_p^{(\mu)}(\nabla v_\mu)\|_{L^{p'}(\mathcal C_{15/16})}
	+2^{2-p}\|\nabla v_\mu-\nabla v_{\mu,\varepsilon_j}\|^{p-1}_{L^{p}(\mathcal C_{15/16})}\longrightarrow 0,
\end{align*}
as $j\rightarrow\infty$. Moreover, we have from \eqref{AE96} that
\begin{align*}
	&\sup_j\|\nabla w_j-\nabla v_{\mu,\varepsilon_j}\|_{L^p(\mathcal C_{15/16})}\notag\\
	&\le \sup_j\|\nabla w_j\|_{L^p(\mathcal C_{15/16})}
	+\sup_j\|\nabla v_{\mu,\varepsilon_j}\|_{L^p(\mathcal C_{15/16})}
	<\infty .
\end{align*}
Therefore, a consequence of these above facts gives that
\begin{align*}
\int_{\mathcal C_{15/16}}\bigl(A_p^{(\mu)}(\nabla w_j)-A_p^{(\mu)}(\nabla v_{\mu,\varepsilon_j})\bigr):(\nabla w_j-\nabla v_{\mu,\varepsilon_j})dxdt\longrightarrow0,\quad\text{as }j\rightarrow\infty.
\end{align*}
For simplicity, write
\begin{align*}
S_j=\bigl(\mu^2+|\nabla w_j|^2+|\nabla v_{\mu,\varepsilon_j}|^2\bigr)^{1/2}.
\end{align*}
A direct calculation shows that for $1<p<2,$
\begin{align*}
	&\bigl(A_p^{(\mu)}(\nabla w_j)
	-A_p^{(\mu)}(\nabla v_{\mu,\varepsilon_j})\bigr):
	(\nabla w_j-\nabla v_{\mu,\varepsilon_j})\\
	&\geq\! (p-1)|\nabla w_j-\nabla v_{\mu,\varepsilon_j}|^2
	\int_0^1
	\bigl(\mu^2+
	|(1-\tau)\nabla v_{\mu,\varepsilon_j}
	+\tau\nabla w_j|^2\bigr)^{(p-2)/2}d\tau\\
	&\geq\! (p-1)S_j^{p-2}
	|\nabla w_j-\nabla v_{\mu,\varepsilon_j}|^2.
\end{align*}
Then we obtain
\begin{align*}
\int_{\mathcal C_{15/16}}
S_j^{p-2}|\nabla w_j-\nabla v_{\mu,\varepsilon_j}|^2dxdt\longrightarrow0,\quad \text{as }j\rightarrow\infty.
\end{align*}
This, combined with H\"older's inequality and \eqref{AE96}, gives that
\begin{align*}
	&\int_{\mathcal C_{15/16}}
	|\nabla w_j-\nabla v_{\mu,\varepsilon_j}|^pdxdt=\int_{\mathcal C_{15/16}}
	\bigl(S_j^{p-2}|\nabla w_j-\nabla v_{\mu,\varepsilon_j}|^2\bigr)^{p/2}S_j^{p(2-p)/2}dxdt\\
	&\leq\!
	\bigg(\int_{\mathcal C_{15/16}}
	S_j^{p-2}|\nabla w_j-\nabla v_{\mu,\varepsilon_j}|^2dxdt\bigg)^{p/2}
	\bigg(\int_{\mathcal C_{15/16}}S_j^pdxdt\bigg)^{(2-p)/2}
	\longrightarrow0,
\end{align*}
as $j\rightarrow\infty.$ Since $\nabla v_{\mu,\varepsilon_j}\to\nabla v_\mu$ in $L^p(\mathcal C_{15/16})$, it then follows that $\nabla w_j\to\nabla v_\mu$ strongly in $L^p(\mathcal C_{15/16})$, which implies that
\begin{align*}
E_j=\int_{\mathcal C_{7/8}}|\nabla w_j|^pdxdt\longrightarrow\int_{\mathcal C_{7/8}}|\nabla v_\mu|^pdxdt,\quad\text{as }j\rightarrow\infty.
\end{align*}
Passing to a subsequence, not relabeled, we also have
\(\nabla w_j\to\nabla v_\mu\) almost everywhere in
\(\mathcal C_{15/16}\). Since \(\eta=1\) on \(\mathcal C_{3/4}\), it follows from Fatou's lemma and \eqref{AE97} that
\begin{align*}
	&\int_{\mathcal C_{3/4}}|\nabla v_\mu|^{2n}dxdt
	\le \liminf_{j\to\infty}
	\int_{\mathcal C_{3/4}}|\nabla w_j|^{2n}dxdt\le \liminf_{j\to\infty}
	\int_{\mathcal C_{7/8}}\eta^{4n}|\nabla w_j|^{2n}dxdt\notag\\
	&\leq\! 2\mu^{2n}
	+C(n,p)\bigl(M^{2n-p}+M^{2(2n-p)/p}\bigr)
	\int_{\mathcal C_{7/8}}|\nabla v_\mu|^pdxdt,
\end{align*}
which, in combination with \eqref{AE40} and $0<\mu\leq1$, reads that 
\begin{align}\label{AE99}
	\int_{\mathcal C_{3/4}}G_\mu^{2n}dxdt
	\le& C\big(1+\bigl(M^{2n-p}+M^{2(2n-p)/p}\bigr)
	(1+M^2+M^p)\big)\notag\\
	\leq& C(n,p)(1+M^{4n/p}),
\end{align}
where we also utilized the fact that
\begin{align*}
G_\mu^{2n}
=(\mu^2+|\nabla v_\mu|^2)^n
\le 2^{n-1}(1+|\nabla v_\mu|^{2n}).
\end{align*}
Moreover, $1<p<2$ implies \(G_\mu^{2n+p-2}\le1+G_\mu^{2n}\).\ Then applying \eqref{fin:power} with $m=2n$, $R=3/4$, and $r=1/2$, it follows from \eqref{AE99} that
\begin{align*}
	\operatorname*{ess\,sup}_{-1/2<t<0}
	\int_{B_{1/2}}|\nabla v_\mu(x,t)|^{2n}dx
	\le& C\int_{\mathcal C_{3/4}}
	\bigl(G_\mu^{2n}+G_\mu^{2n+p-2}\bigr)dxdt\\
	\le& C(n,p)(1+M^{4n/p}).
\end{align*}
This completes the proof of \eqref{AE100}.
	
\noindent\noindent{\bf Step 5.}\ For $p>1$, set $\bar{c}_{p}=2^{(p-1)/2}$.\ From \eqref{AE101}, \eqref{AE102} and \eqref{AE103}, we obtain that for $0<\mu\leq1,$
\begin{align*}
	&\bigl(A_p^{(\mu)}(\nabla v_\mu)-A_p(\nabla v)\bigr):
	(\nabla v_\mu-\nabla v)\\
	&\geq\! |\nabla v_\mu|^p-\mu^p+|\nabla v|^p
	-\bar{c}_{p}\mu^{p-1}|\nabla v|
	-\bar{c}_{p}|\nabla v_\mu|^{p-1}|\nabla v|
	-|\nabla v_\mu|\,|\nabla v|^{p-1},
\end{align*}
which, combined with Young's inequality, gives that
\begin{align}\label{AE105}
	&\bigl(A_p^{(\mu)}(\nabla v_\mu)-A_p(\nabla v)\bigr):
	(\nabla v_\mu-\nabla v)\ge \frac12|\nabla v_\mu|^p
	-C(p)(\mu^p+|\nabla v|^p).
\end{align}
Testing the difference equation for $v_\mu-v$ with $v_\mu-v$, we have from Steklov averaging argument that
\begin{align*}
	&\frac12\|v_\mu(\cdot,0)-v(\cdot,0)\|_{L^2(B_1)}^2
	+\int_{\mathcal C_1}
	\bigl(A_p^{(\mu)}(\nabla v_\mu)-A_p(\nabla v)\bigr):
	(\nabla v_\mu-\nabla v)dxdt=0,
\end{align*}
which, together with \eqref{AE105}, yields that
\begin{align}\label{AE106}
	&\int_{\mathcal C_1}|\nabla v_\mu|^pdxdt\leq\! C(p)\bigg(1+\int_{\mathcal C_1}|\nabla v|^pdxdt\bigg).
\end{align}
Returning to the difference energy identity on $(-1,s)$ with $-1<s\le0$, we obtain
\begin{align*}
	&\frac12\|v_\mu(\cdot,s)-v(\cdot,s)\|_{L^2(B_1)}^2+\int_{B_1\times(-1,s)}\bigl(A_p^{(\mu)}(\nabla v_\mu)-A_p^{(\mu)}(\nabla v)\bigr):(\nabla v_\mu-\nabla v)dxdt\\
	&=\int_{B_1\times(-1,s)}\bigl(A_p(\nabla v)-A_p^{(\mu)}(\nabla v)\bigr):(\nabla v_\mu-\nabla v)dxdt.
\end{align*}
This, in combination with the monotonicity of $A_p^{(\mu)}$ and H\"older's inequality, gives that
\begin{align}\label{AE109}
	&\frac12\sup_{-1\le s\le0}\|v_\mu(\cdot,s)-v(\cdot,s)\|_{L^2(B_1)}^2\notag\\
	&\leq\!\|A_p^{(\mu)}(\nabla v)-A_p(\nabla v)\|_{L^{p'}(\mathcal C_1)}\|\nabla v_\mu-\nabla v\|_{L^p(\mathcal C_1)}\longrightarrow0,\quad\text{as }\mu\rightarrow0.
\end{align}
Indeed, the second factor is uniformly bounded by utilizing \eqref{AE106}. The first tends to zero by dominated convergence theorem, since $A_p^{(\mu)}(\nabla v)\to A_p(\nabla v)$ almost everywhere
and
\begin{align*}
|A_p^{(\mu)}(\nabla v)-A_p(\nabla v)|^{p'}
\le C(p)(1+|\nabla v|^p)\in L^1(\mathcal C_1).
\end{align*}
Combining \eqref{AE107}, \eqref{AE100} and the Banach--Alaoglu theorem, we can find a sequence $\mu_k\rightarrow0$ and a matrix field $\Xi$ such that
\begin{align*}
\nabla v_{\mu_k}\xrightharpoonup{\;*\;}\Xi,
\quad\text{in }L^\infty((-1/2,0);L^{2n}(B_{1/2})).
\end{align*}
For every $\Phi\in C_0^\infty(B_{1/2}\times(-1/2,0);\mathbb R^{N\times n})$, it follows from \eqref{AE109} that
\begin{align*}
	&\int_{B_{1/2}\times(-1/2,0)}\Xi:\Phi dxdt=\lim_{k\to\infty}\int_{B_{1/2}\times(-1/2,0)}\nabla v_{\mu_k}:\Phi dxdt\notag\\
	&=-\lim_{k\to\infty}\int_{B_{1/2}\times(-1/2,0)}v_{\mu_k}\cdot\operatorname{div}\Phi dxdt=-\int_{B_{1/2}\times(-1/2,0)}v\cdot\operatorname{div}\Phi dxdt.
\end{align*}
Thus $\Xi=\nabla v$ in the sense of distributions.\ By weak-star lower semicontinuity, we deduce from \eqref{AE107} and \eqref{AE100} that
\begin{align*}
	\operatorname*{ess\,sup}_{-1/2<t<0}
	\|\nabla v(\cdot,t)\|_{L^{2n}(B_{1/2})}
	\le& \liminf_{k\to\infty}
	\operatorname*{ess\,sup}_{-1/2<t<0}
	\|\nabla v_{\mu_k}(\cdot,t)\|_{L^{2n}(B_{1/2})}\\
	\le& C(n,p)\bigl(1+M^{\max\{p/2,\,2/p\}}\bigr).
\end{align*}
This proves \eqref{AE43}.\ By Morrey's inequality, it follows that for $t\in(-1/2,0)$,
\begin{align*}
|v(x,t)-v(y,t)|\le C(n)\|\nabla v(\cdot,t)\|_{L^{2n}(B_{1/2})}|x-y|^{1/2},\quad x,y\in B_{1/2}.
\end{align*}
For $0<\rho\le1/2$ and $x\in B_\rho$, we obtain from \eqref{AE43} that
\begin{align*}
	\bigg|v(x,t)-\frac{1}{|B_\rho|}\int_{B_\rho}v(y,t)dy\bigg|
	\le& \frac{1}{|B_\rho|}
	\int_{B_\rho}|v(x,t)-v(y,t)|dy\\
	\le& C(n,p)\bigl(1+M^{\max\{p/2,\,2/p\}}\bigr)\rho^{1/2}.
\end{align*}
Then taking the quadratic mean in $x$, we deduce that \eqref{AE112} holds for almost every $t\in(-1/2,0)$.\ To extend the estimate to every $t\in[-1/2,0]$, observe from the triangle inequality that for $f,g\in L^2(B_\rho;\mathbb R^N)$,
\begin{align*}
\Big|\inf_{c\in\mathbb R^N}\|f-c\|_{L^2(B_\rho)}-\inf_{c\in\mathbb R^N}\|g-c\|_{L^2(B_\rho)}\Big|
\leq \|f-g\|_{L^2(B_\rho)}.
\end{align*}
Therefore, for each fixed $0<\rho\leq\frac{1}{2}$, the map
\begin{align*}
t\longmapsto |B_\rho|^{-1/2}\inf_{c\in\mathbb R^N}\|v(\cdot,t)-c\|_{L^2(B_\rho)}
\end{align*}
is continuous by the $L^2$-continuity of $v$ in time.\ Hence \eqref{AE112} holds at every $t\in[-1/2,0]$.

\end{proof}

\begin{remark}
By \eqref{AE40}, we obtain that for any $p>1$,
\begin{align}\label{AE116}
\int_{\mathcal C_{7/8}}G_\mu^p dxdt \leq\! C(n,p)(1+M^2+M^p).
\end{align}
For $p\ge2$, we have $G_\mu^2\le 1+G_\mu^p$. This, together with \eqref{AE116}, bounds $\int_{\mathcal C_{7/8}}G_\mu^2dxdt$. Therefore, both terms on the right-hand side of \eqref{fin:power} are controlled when $m=2$, and then finitely many Sobolev iteration steps yield the desired gradient estimate in \eqref{AE107}.\ However, for $1<p<2$, $\int_{\mathcal C_{7/8}}G_\mu^pdxdt$ does not control $\int_{\mathcal C_{7/8}}G_\mu^2dxdt$, so the iteration cannot start at $m=2$ from the bound in \eqref{fin:power}. 
\end{remark}

\section{H\"older estimates with explicit exponents}\label{SEC005}

We are now ready to present the proof of Theorem \ref{thm:main}.
\vspace{-0.3\baselineskip}
\begin{proof}[Proof of Theorem \ref{thm:main}]
\noindent\noindent{\bf Step 1.}\ Fix $x_0\in\Omega$ and $t_0\in [-T+\delta,0]$.\ Choose $R>0$ such that $B_R(x_0)\Subset\Omega$ and $t_{\ast}:=t_0-R^p>-T$. Let $\hat{u}$ satisfy
	\begin{align}\label{AE186}
	\begin{cases}
		\partial_t \hat{u}-\Div A_p(\nabla \hat{u})=0, & \text{in }B_R(x_{0})\times(t_{\ast},t_0],\\
		\hat{u}=u, & \text{on }\partial_{pa}(B_R(x_{0})\times(t_{\ast},t_0]).
	\end{cases}
	\end{align}
For any fixed $e\in\mathbb S^{N-1}$, set $k_e=\bigl(e\cdot\hat u-\|u\|_{L^\infty(\Omega_T)}\bigr)_+ .$ Testing \eqref{AE186} with $k_e e$ and using Steklov averaging in time, we obtain that for every $s\in[t_{\ast},t_0]$,
\begin{align*}
	\frac12\|k_e(\cdot,t)\|_{L^2(B_R(x_{0}))}^2+\int_{(B_R(x_{0})\times(t_{\ast},s))\cap \{e\cdot\hat u>\|u\|_{L^\infty(\Omega_T)}\}}
	|\nabla\hat u|^{p-2}|\nabla(e\cdot\hat u)|^2dxdt=0,
\end{align*}
which indicates that $k_e(x,t)=0$ for a.e.\ $(x,t)\in B_R(x_{0})\times[t_{\ast},t_0]$.\ Let $\mathcal D$ be a countable dense subset of $\mathbb S^{N-1}$. Then we have
\begin{align}\label{AE135}
	|\hat u(x,t)|=\sup_{e\in\mathcal D}e\cdot\hat u(x,t)\leq \|u\|_{L^\infty(\Omega_T)},
	\quad\text{for a.e. }(x,t)\in B_R(x_{0})\times[t_{\ast},t_0].
\end{align}	
Note that $w:=\hat{u}-u$ solves
	\begin{align*}
	\begin{cases}	
	\partial_t w-\Div\big(A_p(\nabla u+\nabla w)-A_p(\nabla u)\big)=-b(x,t,u), & \text{in }B_R(x_{0})\times(t_{\ast},t_0],\\
	w=0, & \text{on }\partial_{pa}(B_R(x_{0})\times(t_{\ast},t_0]).
	\end{cases}
	\end{align*}
For any $P,Z\in\mathbb R^{N\times n}$, we have
\begin{align*}
	&|A_p(P+Z)-A_p(P)|\le (|P|+|Z|)^{p-1}+|P|^{p-1}\\
	&\leq\! \bigl(1+\max\{1,2^{p-2}\}\bigr)\bigl(|P|^{p-1}+|Z|^{p-1}\bigr),
\end{align*}
where we also used the following inequality:
\begin{align*}
	(a+b)^{p-1}\leq\! \max\{1,2^{p-2}\}\big(a^{p-1}+b^{p-1}\big),\quad a,b\ge0.
\end{align*}
Using $|P+Z|^p\ge 2^{1-p}|Z|^p-|P|^p$ and Young's inequality, we obtain
\begin{align}\label{AE130}
	&\big(A_p(P+Z)-A_p(P)\big):Z
	=|P+Z|^p-A_p(P+Z):P-A_p(P):Z\notag\\
	&\geq\! \frac1p|P+Z|^p-\frac1p|P|^p-|P|^{p-1}|Z|\ge \frac{2^{1-p}}p|Z|^p-\frac2p|P|^p-|P|^{p-1}|Z|\notag\\
	&\geq\! \frac{1}{p2^p}|Z|^p-\bigg(\frac2p+\frac{2^{p'}}{p'}\bigg)|P|^p,\quad p'=\frac{p}{p-1}.
\end{align}
For simplicity, write
\begin{align*}
	b_{u}(x,t)=b(x,t,u),\quad \mathcal{S}:=\sup_{t_{\ast}\le t\le t_0}\|w(\cdot,t)\|_{L^2(B_R(x_{0}))}^2.
\end{align*}
Then by testing the above difference equation with $w$ via Steklov averaging, we deduce from H\"older's and Young's inequalities that for every $s\in[t_{\ast},t_0]$,
\begin{align}\label{AE132}
	&\frac12\|w(\cdot,s)\|_{L^2(B_R(x_{0}))}^2+\int_{B_R(x_{0})\times(t_{\ast},s)}\big(A_p(\nabla u+\nabla w)-A_p(\nabla u)\big):\nabla wdxdt\notag\\
	&=-\int_{B_R(x_{0})\times(t_{\ast},s)}b_{u}\cdot wdxdt\leq \mathcal{S}^{1/2}\int_{t_{\ast}}^{t_0}\|b_{u}(\cdot,t)\|_{L^2(B_R(x_{0}))}dt\notag\\
	&\leq\! \frac14 \mathcal{S}+\bigg(\int_{t_{\ast}}^{t_0}\|b_{u}(\cdot,t)\|_{L^2(B_R(x_{0}))}dt\bigg)^2.
\end{align}
Using \eqref{AE130} and \eqref{AE132}, it follows from H\"{o}lder's inequality that for a.e. $t\in(t_{\ast},t_0)$,
	\begin{align*}
		\frac12\frac{d}{dt}\|w(\cdot,t)\|_{L^2(B_R(x_{0}))}^2\le\|b_{u}(\cdot,t)\|_{L^2(B_R(x_{0}))}\|w(\cdot,t)\|_{L^2(B_R(x_{0}))}.
	\end{align*}
This, together with the fact that $q>n\ge2$ and $(t_0-t_{\ast})^{1/p}=R$, shows that
		\begin{align}\label{eq:replacement-error}
			&\sup_{t_{\ast}\le t\le t_0}|B_R(x_{0})|^{-1/2}\|w(\cdot,t)\|_{L^2(B_R(x_{0}))}\leq |B_R(x_{0})|^{-1/q}\int_{t_{\ast}}^{t_0}\|b_{u}(\cdot,t)\|_{L^q(B_R(x_{0}))}dt\notag\\
			&\leq\! |B_1|^{-1/q}R^{1-n/q}\|b_{u}\|_{L^{p'}((t_{\ast},t_0);L^q(B_R(x_{0})))}\le |B_1|^{-1/q}R^\kappa\mathcal Q_3,
		\end{align}
where $\kappa=1-n/q$ and $\mathcal{Q}_{3}$ is defined in \eqref{AE23}.	
	
\noindent\noindent{\bf Step 2.}\ Performing the change of variables $v(y,s)=\hat{u}(x_0+Ry,t_0+R^ps)$, we have from \eqref{AE135} that
\begin{align*}
	\partial_s v-\Div A_p(\nabla v)=0,\quad  |v|\le \|u\|_{L^\infty(\Omega_T)},\quad\text{in }B_1\times(-1,0].
\end{align*}
For any ball $B\subset\mathbb{R}^{n}$ and $f\in L^2(B;\mathbb R^N)$, define its $L^2$ mean oscillation on $B$ by
\begin{align*}
	\operatorname{osc}_2(f;B)=\inf_{c\in\mathbb R^N}\left(\frac1{|B|}\int_B |f-c|^2dx\right)^{1/2}.
\end{align*}
For \(0<r\le R/2\), it follows from \eqref{AE112} that
\begin{align*}
\operatorname{osc}_2\bigl(\hat{u}(\cdot,t_0);B_r(x_0)\bigr)
=\operatorname{osc}_2\bigl(v(\cdot,0);B_{r/R}\bigr)
\le C_{\ast}\left(\frac rR\right)^{1/2},
\end{align*}
where $C_{\ast}:=C(n,p)\bigl(1+\|u\|_{L^\infty(\Omega_T)}^{\max\{p/2,2/p\}}\big).$ Combining this and \eqref{eq:replacement-error}, we obtain
	\begin{align}\label{eq:two-radii}
			\operatorname{osc}_2(u(\cdot,t_0);B_r(x_0))
			\leq& \operatorname{osc}_2(\hat{u}(\cdot,t_0);B_r(x_0))+|B_r|^{-1/2}\|w(\cdot,t_0)\|_{L^2(B_R(x_{0}))}\notag\\
			\leq& C_{\ast}(r/R)^{1/2}+|B_1|^{-1/q}\mathcal Q_3(R/r)^{n/2}R^\kappa.
	\end{align}
Fix $\Omega_{\ast}\Subset\Omega$ and $0<\delta<\min\{1,T\}$. Define
\begin{align*}
R_{\ast}=\min\big\{\operatorname{dist}(\Omega_{\ast},\partial\Omega)/8,
(\delta/2)^{1/p}\big\}.
\end{align*}
For $t_0\in [-T+\delta,0]$ and $0<R\le R_{\ast}$, we have
\begin{align*}
t_0-R^p\geq -T+\delta-R_{\ast}^p\geq -T+\delta/2.
\end{align*}
Then $[t_0-R^p,t_0]\subset [-T+\delta/2,0]$.\ Moreover, we have $B_R(x_0)\subset\Omega$ whenever $\operatorname{dist}(x_0,\Omega_{\ast})\le 2R_{\ast}$. For $0<r\le R_{\ast}$, choose
\begin{align*}
R=R_{\ast}\Big(\frac r{R_{\ast}}\Big)^{\sigma},\quad \sigma:=\frac{n+1}{n+1+2\kappa}.
\end{align*}
Then we have
\begin{align*}
\Big(\frac rR\Big)^{1/2}
=\Big(\frac r{R_{\ast}}\Big)^\alpha,
\quad
\Big(\frac Rr\Big)^{n/2}R^\kappa
=R_{\ast}^\kappa\Big(\frac r{R_{\ast}}\Big)^\alpha,
\end{align*}
where $\alpha=(1-\sigma)/2$ is defined in \eqref{A96}. If $(r/R_{\ast})^{1-\sigma}\le 1/2$, we have $2r\le R$. It then follows from \eqref{eq:two-radii} that
\begin{align*}
\operatorname{osc}_2(u(\cdot,t_0);B_r(x_0))\leq \big(C_{\ast}+|B_1|^{-1/q}\mathcal Q_3 R_{\ast}^\kappa\big)\Big(\frac r{R_{\ast}}\Big)^\alpha.
\end{align*}
If \((r/R_{\ast})^{1-\sigma}>1/2\), we have \((r/R_{\ast})^\alpha>1/\sqrt{2}\). Then we deduce
\begin{align*}
\operatorname{osc}_2(u(\cdot,t_0);B_r(x_0))
\le \bigg(\frac{1}{|B_r(x_0)|}
\int_{B_r(x_0)}|u(x,t_0)|^2dx\bigg)^{1/2}
\le \mathcal{Q}_{1}
\le \sqrt{2}\mathcal{Q}_{1}\Big(\frac r{R_{\ast}}\Big)^\alpha,
\end{align*}
where $\mathcal{Q}_{1}$ is defined by \eqref{AE23}.\ Combining these two cases, we obtain that for every $0<r\le R_{\ast}$,
\begin{equation}\label{eq:slice-camp}
	\operatorname{osc}_2(u(\cdot,t_0);B_r(x_0))
	\le \mathcal{M}_{\ast}\Big(\frac r{R_{\ast}}\Big)^\alpha,
	\quad
	\mathcal{M}_{\ast}:=C_{\ast}+|B_1|^{-1/q}\mathcal Q_3 R_{\ast}^\kappa+\sqrt{2}\mathcal{Q}_{1}.
\end{equation}	
	
\noindent\noindent{\bf Step 3.}\ For $0<r\le R_{\ast}$, $x\in\Omega_{\ast}$ and $t\in [-T+\delta,0]$, denote
	\begin{align*}
	\mathfrak{m}_{r}(x,t)=\frac{1}{|B_r(x)|}\int_{B_r(x)}u(y,t)dy.
	\end{align*}
Then we have from H\"{o}lder's inequality that for $0<s\le r\le R_\ast$, 
\begin{align}\label{AE156}
	&|\mathfrak m_s(x,t)-\mathfrak m_r(x,t)|
	=\bigg|\frac{1}{|B_s(x)|}\int_{B_s(x)}
	\bigl(u(y,t)-\mathfrak m_r(x,t)\bigr)dy\bigg|\notag\\
	&\leq\! \bigg(\frac{1}{|B_s(x)|}\int_{B_r(x)}
	|u(y,t)-\mathfrak m_r(x,t)|^2dy\bigg)^{1/2}=\left(\frac rs\right)^{n/2}
	\operatorname{osc}_2(u(\cdot,t);B_r(x)).
\end{align}
For $j\geq0$, let $r_j=2^{-j}R_\ast$.\ Taking $s=r_{j+1}=r_j/2$ and $r=r_j$, we deduce from \eqref{eq:slice-camp} that
\begin{align*}
|\mathfrak m_{r_{j+1}}(x,t)-\mathfrak m_{r_j}(x,t)|\le 2^{n/2}\mathcal{M}_{\ast}2^{-j\alpha}.
\end{align*}
By the Lebesgue differentiation theorem, we obtain
\begin{align}\label{AE160}
|u(x,t)-\mathfrak m_{r_j}(x,t)|\le 2^{n/2}\mathcal{M}_{\ast}\sum_{k=j}^{\infty}2^{-k\alpha}
=\frac{2^{n/2}\mathcal{M}_{\ast}}{1-2^{-\alpha}}\Big(\frac{r_j}{R_\ast}\Big)^\alpha.
\end{align}
For any $0<r\le R_\ast$, choose $j\ge0$ such that $r/2<r_j\le r$.\ Then it follows from \eqref{eq:slice-camp} and \eqref{AE156} that
\begin{align*}
	|\mathfrak m_{r_j}(x,t)-\mathfrak m_r(x,t)|
	&\leq\Big(\frac{r}{r_j}\Big)^{n/2}
	\operatorname{osc}_2(u(\cdot,t);B_r(x))
	\leq 2^{n/2}\mathcal{M}_{\ast}\Big(\frac{r}{R_\ast}\Big)^\alpha,
\end{align*}
which, together with \eqref{AE160}, gives that for $x\in\Omega_{\ast}$ and $t\in [-T+\delta,0]$,
\begin{align}\label{AE165}
	|u(x,t)-\mathfrak m_r(x,t)|\leq C(n,\alpha)\mathcal{M}_{\ast}\Big(\frac r{R_\ast}\Big)^\alpha,
	\quad 0<r\leq R_\ast.
\end{align}	
Fix $t\in [-T+\delta,0]$ and $x,y\in\Omega_\ast$.\ Suppose first that $0<d:=|x-y|\le R_\ast/2$. Then we have $B_d(x)\cup B_d(y)\subset B_{2d}(x)$.\ Similar to \eqref{AE156}, we obtain that for each $z\in\{x,y\}$,
\begin{align*}
	|\mathfrak m_d(z,t)-\mathfrak m_{2d}(x,t)|
	&\le 2^{n/2}\operatorname{osc}_2(u(\cdot,t);B_{2d}(x)).
\end{align*}
This, combined with the triangle inequality and \eqref{eq:slice-camp}, leads to that
\begin{align*}
|\mathfrak m_d(x,t)-\mathfrak m_d(y,t)|
\leq 2^{1+n/2}\operatorname{osc}_2(u(\cdot,t);B_{2d}(x))
\leq 2^{1+n/2+\alpha}\mathcal{M}_{\ast}\Big(\frac d{R_\ast}\Big)^\alpha.
\end{align*}
Combining this and \eqref{AE165}, it follows that
\begin{align}\label{AE190}
	|u(x,t)-u(y,t)|
	\le& |u(x,t)-\mathfrak m_d(x,t)|+|\mathfrak m_d(x,t)-\mathfrak m_d(y,t)|+|\mathfrak m_d(y,t)-u(y,t)|\notag\\
	\le& C(n,\alpha)\mathcal{M}_{\ast}\Big(\frac d{R_\ast}\Big)^\alpha.
\end{align}
On the other hand, if $d>R_\ast/2$, then we have \((d/R_\ast)^\alpha>2^{-\alpha}\). This implies that
\begin{align}\label{AE191}
|u(x,t)-u(y,t)|\leq 2\mathcal{Q}_{1}\leq 2^{1+\alpha}\mathcal{M}_{\ast}\Big(\frac d{R_\ast}\Big)^\alpha.
\end{align}
	
For $x\in\Omega_\ast$, $t,s\in [-T+\delta,0]$ and $0<r\leq R_\ast$, we deduce from H\"{o}lder's inequality and
\eqref{eq:timeinput} that
\begin{align*}
	&|\mathfrak m_r(x,t)-\mathfrak m_r(x,s)|\leq |B_r(x)|^{-1/2}\|u(\cdot,t)-u(\cdot,s)\|_{L^2(B_r(x))}\notag\\
	&\leq\!\mathscr{C}r^{-n/2}|t-s|^{1/(p+1)},\quad \mathscr{C}:=C\big(\mathcal Q_1+\mathcal Q_2^{p/2}+\mathcal Q_3\big)\delta^{-1/p},
\end{align*}
where $C=C(p,T,|\Omega|)$ and $\mathrm{Q}_{i}$, $i=1,2,3$ are defined by \eqref{AE23}. This, in combination with \eqref{AE165}, reads that
\begin{align}\label{AE192}
	|u(x,t)-u(x,s)|
	\leq& |u(x,t)-\mathfrak m_r(x,t)|+|\mathfrak m_r(x,t)-\mathfrak m_r(x,s)|+|\mathfrak m_r(x,s)-u(x,s)|\notag\\
	\leq& 2C(n,\alpha)\mathcal{M}_{\ast}\Big(\frac r{R_\ast}\Big)^\alpha+\mathscr{C}r^{-n/2}|t-s|^{\gamma},
\end{align}	
where $\gamma=1/(p+1)$ is defined in \eqref{A96}. For $0<|t-s|\le1$, pick $r=R_{\ast}|t-s|^{2\gamma/(2\alpha+n)}$. Then we derive
	\begin{align*}
	(r/R_{\ast})^\alpha=|t-s|^{\beta},\quad
	r^{-n/2}|t-s|^{\gamma}=R_{\ast}^{-n/2}|t-s|^{\beta},
	\end{align*}
where $\alpha,\beta,\gamma$ are specified in \eqref{A96}. Then we obtain from \eqref{AE192} that
\begin{align}\label{AE193}
|u(x,t)-u(x,s)|\leq\!\big(2C(n,\alpha)\mathcal{M}_{\ast}+\mathscr{C}R_{\ast}^{-n/2}\big)|t-s|^{\beta}.
\end{align}	
For $|t-s|>1$, we directly have
\begin{align*}
|u(x,t)-u(x,s)|\leq2\mathcal{Q}_{1}\leq 2\mathcal{Q}_{1}|t-s|^{\beta}.	
\end{align*}
This, combined with \eqref{AE190}--\eqref{AE191} and \eqref{AE193}, shows that for $x,y\in\Omega_\ast$ and $t,s\in [-T+\delta,0]$,
\begin{align*}
	|u(x,t)-u(y,s)|\leq C(n,\alpha)\mathcal{M}_{\ast}R_{\ast}^{-\alpha}|x-y|^{\alpha}+\big(2C(n,\alpha)\mathcal{M}_{\ast}+\mathscr{C}R_{\ast}^{-n/2}\big)|t-s|^{\beta},
\end{align*}		
which, together with Theorem \ref{thm08} and Lemma \ref{thm03}, shows that Theorem \ref{thm:main} holds.	

\end{proof}

%
%

\noindent{\bf{\large Acknowledgements.}} Z. Zhao was partially supported by NSFC (No.\ 12501254).



\end{document}